\documentclass[11pt]{article}
\usepackage[a4paper,margin=1in]{geometry}
\usepackage[T1]{fontenc}
\usepackage[utf8]{inputenc}
\usepackage{lmodern}
\usepackage{amsmath,amssymb,amsthm,mathtools}
\usepackage{bm,booktabs,enumitem,microtype}
\usepackage[hidelinks]{hyperref}
\usepackage[nameinlink,capitalise,noabbrev]{cleveref}

\newtheorem{theorem}{Theorem}[section]
\newtheorem{lemma}[theorem]{Lemma}
\newtheorem{proposition}[theorem]{Proposition}
\newtheorem{corollary}[theorem]{Corollary}

\theoremstyle{definition}
\newtheorem{definition}[theorem]{Definition}

\newtheorem{remark}[theorem]{Remark}

\newcommand{\GF}{\operatorname{GF}}

\newcommand{\GL}{\operatorname{GL}}
\newcommand{\Der}{\operatorname{Der}}
\newcommand{\Res}{\operatorname{Res}}

\newcommand{\eps}{\varepsilon}
\newcommand{\cB}{\mathcal{B}}
\newcommand{\cD}{\mathcal{D}}
\newcommand{\cF}{\mathcal{F}}

\newcommand{\cX}{\mathcal{X}}

\newcommand{\qbinom}[3][q]{\genfrac{[}{]}{0pt}{}{#2}{#3}_{#1}}

\begin{document}
	\date{}
\title{$q$-Analogs of $t\frac12$-designs\footnote{Supported by  National Natural Science Foundation of China under Grant 12571346.}}	
\author{
	{\small Yakun  Wu,}  {\small Junling  Zhou}\\
	{\small School of Mathematics and Statistics}\\ {\small Beijing Jiaotong University}\\
	{\small Beijing  100044, China}\\
	{\small jlzhou@bjtu.edu.cn}\\
}
\maketitle
	
\begin{abstract}
	$t\frac12$-Designs were introduced by Neumaier as a class of
	incidence structures between $t$-designs and $(t+1)$-designs.
	In this paper, we introduce $q$-analogs of $t\frac12$-designs and  show that all $q$-analogs
	of $t\frac12$-designs are precisely the subspace $(t+1)$-designs for $2\le t<k\le v$. For $t=1$, we characterize spreads as $q$-analogs of $1\frac{1}{2}$-designs. 
	We prove that polar $2$-designs with Lagrangian blocks
	in symplectic polar spaces are $q$-analogs of
	$1\frac12$-designs.
	We also give a recursive construction of $q$-analogs of
	$1\frac12$-designs
	using field reduction.
\end{abstract}
	
	
	
\section{Introduction}

A finite incidence structure $\mathcal D=(P,\mathcal B,\in)$
consists of a finite set $P$ of points and a set
$\mathcal B$ of subsets of $P$, called \emph{blocks}, with
incidence $\in$ given between points and blocks.
An incident point--block pair $(x,A)$ is called a
\emph{flag}, that is, $x \in A$ and $A \in \cB$. 
The incidence structure $\mathcal D=(P,\cB)$ is a
$t$-$(v,k,\lambda)$ design if $|P|=v$, every block of $\cB$
contains $k$ points and every $t$-subset of $P$
is contained in exactly $\lambda$ blocks.
In 1980, Neumaier \cite{Neumaier1980} introduced
$t\frac12$-designs by imposing an additional 
condition on $t$-designs.
A $t$-design $\mathcal D=(P,\mathcal B)$ is called
a \emph{$t\frac12$-design} if it satisfies the following
property:
	for every $t$-subset $T\subseteq P$ and every block
	$B\in\mathcal B$, the number of flags $(x,A)$ such that
	$x\in B\setminus T$ and $T\cup\left\lbrace x\right\rbrace \subseteq A$ depends only
	on $|T\cap B|$.

Neumaier \cite{Neumaier1980} obtained a complete classification
of $t\frac12$-designs for $t\ge2$. He proved that every
$t\frac12$-design with $t\ge4$ is a $(t+1)$-design.
Moreover, every $2\frac12$-design is either a $3$-design
or a multiple of a symmetric $2$-design; every
$3\frac12$-design is either a $4$-design or a multiple
of a Hadamard $3$-design. For $t=1$, these structures are also known as partial
geometric designs and are closely related to strongly
regular graphs \cite{BrouwerOlmezSong2012}. Since then, numerous constructions of $1\frac12$-designs
have been developed, including those presented in
\cite{feng,SongTranel2022}
and the references therein.

Following the viewpoint introduced by Tits~\cite{Tits1957}, combinatorics
on finite sets can be regarded as the formal limit, as $q\to1$,
of combinatorics on vector spaces over $\GF(q)$.
This analogy relates the subset lattice of a $v$-element set
to the subspace lattice of a $v$-dimensional vector space
over $\GF(q)$. Under this correspondence, subsets
and their cardinalities are replaced by subspaces and their
dimensions, respectively, while intersection and union
correspond to subspace intersection and linear span. Delsarte \cite{Delsarte1976} introduced $q$-analogs of $t$-designs,
also known as subspace designs. Their applications to network
coding and distributed storage have stimulated renewed
interest in these structures
\cite{BraunKiermaierWassermann2018}. Motivated by the importance of subspace designs and their
applications, considerable effort has been devoted to their
construction, with various constructions presented in
\cite{Itoh,Suzuki2,Thomas,WZ}.

The study of $q$-analogs has also been extended to
graph-theoretic structures. Braun et al.\
\cite{BraunEtAl2024} introduced $q$-analogs of strongly regular
graphs, established their connections with subspace designs and
obtained a complete classification. Subsequently, Crnkovi\'c et al.\
\cite{CrnkovicEtAl2025} introduced $q$-analogs of divisible
design graphs and Deza graphs. They proved that all
$q$-analogs of divisible design graphs arise from spreads
and are $q$-analogs of strongly regular graphs; they also
constructed $q$-analogs of Deza graphs that are not strongly
regular. These results show that the $q$-analogs of certain combinatorial structures on finite sets possess profound properties, which may be stronger than those of their set-theoretic counterparts.

In this paper, we introduce $q$-analogs of $t\frac12$-designs.
Let $\cD=(V,\cB)$ be a subspace $t$-design. For a $t$-subspace $T$
and a block $B\in\cB$, we count the flags $(x,A)$ for which $x$ is
a point of $B$ outside $T$ and $A$ is a block containing
$\langle T,x\rangle$. We call $\cD$ a $q$-analog of a
$t\frac12$-design if this count depends only on $\dim(T\cap B)$.

Every subspace $(t+1)$-design satisfies this condition.
We ask when the converse holds. To study this question, we
calculate recurrence relations for the flag counts and compare
them with the corresponding counts in a subspace $(t+1)$-design.
The main results of this paper are stated as follows.

\begin{theorem}\label{thm:q-t-half-classification}
	For $2\le t<k\le v$, every $q$-analog of a
	$t\frac12$-design is a subspace $(t+1)$-design.
\end{theorem}

For $t=1$, we first summarize relations among the parameters
of $q$-analogs of $1\frac12$-designs.
We then give a characterization of $k$-spreads using $q$-analogs of $1\frac12$-designs.
Using polar $2$-designs with Lagrangian blocks in symplectic
polar spaces, we construct examples that are not subspace
$2$-designs.
We also give a recursive construction based on field reduction.

The rest of the paper is organized as follows.
Section~\ref{2} reviews the notation and basic results on subspace designs.
Section~\ref{3} introduces $q$-analogs of $t\frac12$-designs, studies
their parameters and basic constructions and proves the
classification theorem for $t\ge2$.
Section~\ref{4} focuses on the case $t=1$. We derive necessary
conditions on the parameters, characterize $k$-spreads by
their flag counts and construct examples from designs in
symplectic polar spaces and by field reduction.
Section~\ref{5} summarizes the main results and poses an open question.
	
	\section{Preliminaries}\label{2}
	
	 Throughout, $q$ is a prime power and $V$ is a $v$-dimensional
	vector space over $\GF(q)$. 
	For $0\le k\le v$, let $\qbinom{V}{k}$ be the set of all
	$k$-dimensional subspaces of $V$. Its cardinality is the \emph{Gaussian binomial coefficients}
	\[
	\qbinom{v}{k}
	=\prod_{j=0}^{k-1}\frac{q^{v-j}-1}{q^{k-j}-1}.
	\]

	For brevity, we adopt the following conventions:
	\begin{itemize}
		\item For Gaussian binomial coefficient, the subscript $q$ can be omitted if no confusion arises.
		\item For $W\subseteq V$, let $\langle W\rangle$ denote its span over $\GF(q)$.
		\item We call an $i$-dimensional subspace an $i$-subspace.
		\item We write $U\le W$ if $U$ is a subspace of $W$.
		One-dimensional subspaces are called \emph{projective points} or simply \emph{points}.
		For a point $x$ and a subspace $U$, we write $x\in U$
		to mean that $x\le U$.
		\item  We write
		$\theta_n=\left[ n\atop 1\right] =(q^n-1)/(q-1)$ for $n\ge1$ and
		set $\theta_0=0$. Thus an $n$-subspace contains $\theta_n$
		points. We repeatedly use
		\begin{equation}\label{eq:theta-difference}
			\theta_a-\theta_b=q^b\theta_{a-b}\quad(a\ge b),
			\qquad \theta_{a+b}=\theta_a+q^a\theta_b,
		\end{equation}
		and, in particular,
		\begin{equation}\label{eq:theta-derived}
			\theta_k-\theta_{i+1}=q(\theta_{k-1}-\theta_i)
			\quad(0\le i\le k-1).
		\end{equation}
	\end{itemize}

We recall the notation and standard facts on $q$-analogs of $t$-designs that will be used throughout the paper.
	\begin{definition}
		Let $0\le t\le k\le v$. A \emph{$q$-analog of a $t$-design} with parameters
		$t$-$(v,k,\lambda)_q$ is a pair $\cD=(V,\cB)$, where $\cB$
		is a collection of $k$-subspaces, called blocks, such that every
		$t$-subspace of $V$ is contained in exactly $\lambda$ blocks. Such a design is also called a \emph{subspace $t$-design}
		or a \emph{$t$-design over $\GF(q)$}.
	\end{definition}

	A design is called \emph{simple} if no block is repeated,
	and \emph{trivial} if every $k$-subspace of $V$ occurs
	with the same multiplicity.
	Throughout this paper, we assume that $\cB\ne\varnothing$.
	Thus, a simple design is trivial precisely when
	$\cB=\left[ V\atop k\right]$.
	
	Two important special cases are $q$-Steiner systems and $\lambda$-fold spreads.
	A subspace $t$-$(v,k,1)_q$ design with $t\ge2$ is called a
	\emph{$q$-Steiner system}, denoted by $\mathcal{S}_q(t,k,v)$. The first nontrivial example of $q$-Steiner systems with $t\ge 2$ was constructed
	by Braun et al. \cite{steiner} and has parameters $2$-$(13,3,1)_2$.
	A subspace $1$-$(v,k,\lambda)_q$ design is called a
	\emph{$\lambda$-fold $k$-spread}.
	When $\lambda=1$, it is simply called a \emph{$k$-spread}.
	
	Next, we present several methods for constructing new subspace designs from known ones.
	
	Let $V$ be a vector space over $\GF(q)$ equipped with
	a nondegenerate symmetric bilinear form
	$\langle\cdot,\cdot\rangle$.
	For a subspace $U\le V$, its \emph{dual subspace} is defined in \cite{Suzuki} by
	\[
	U^\perp
	=\{x\in V:\langle x,u\rangle=0
	\text{ for all }u\in U\}.
	\]
\begin{definition}
	Let $\mathcal{D}=(V,\cB)$ be a $t$-$(v,k,\lambda_t)_q$ design. 
The \emph{dual design} of $\mathcal{D}$ is defined as $$\mathcal{D}^\perp=(V,\{B^\perp:B\in\mathcal{B}\}).$$
\end{definition}
	
\begin{lemma}[{\cite{Suzuki}}]\label{lem:lower-design}
	Let $\mathcal{D}=(V,\cB)$ be a $t$-$(v,k,\lambda_t)_q$ design. 
	\begin{enumerate}
		\item[\rm(i)] $\mathcal{D}$ is also an $s$-$(v,k,\lambda_s)_q$ design for every integer $0\le s\le t$, where
		\[
		\lambda_s=\lambda_t
		\frac{\left[ v-s\atop t-s\right]}{\left[ k-s\atop t-s\right]}.
		\]
		\item[\rm(ii)] Let $t \le v-k$. Then $\mathcal{D}^\perp$ is a $t$-$(v,v-k,\lambda^\perp)_q$ design with
		\[
		\lambda^\perp=\lambda_t \frac{\left[ v-k\atop t\right]}{\left[ k\atop t\right]}.
		\]
	\end{enumerate}
\end{lemma}

	In particular, $b=\lambda_0$ is the number of blocks and
	$r=\lambda_1$ is the number of blocks through each point.
	For a simple $t$-$(v,k,\lambda)_q$ design $\cD$, its \emph{supplementary design} is
	$\overline\cD=(V,\left[ V\atop k\right]\setminus\cB)$ which has parameters
	$t$-$(v,k,\left[ v-t\atop k-t\right]-\lambda)_q$.

\begin{remark}\label{remark}
	Without loss of generality, we assume that $1\le t<\min\left\lbrace k,v-k \right\rbrace $.
	Suppose that $t+k\ge v$ and put $s=v-k$. Then
	$0\le s\le t<k$, so Lemma~\ref{lem:lower-design} implies
	that $\cD$ is an $s$-$(v,k,\lambda_s)_q$ design.
	Applying the duality statement above with strength $s$,
	we find that $\cD^\perp$ is an $s$-$(v,s,\mu)_q$ design,
	where
	$\mu=\lambda_s/\left[ k\atop s\right].$
	Since the blocks of $\cD^\perp$ have dimension $s$,
	every $s$-subspace occurs as a block with
	multiplicity $\mu$. 
	Hence each $k$-subspace occurs in $\cD$ with the same multiplicity.
	Thus $\cD$ is trivial.
\end{remark}
	We next recall derived and residual designs.	
		\begin{definition}
		Let $\cD=(V,\cB)$ be a $t$-$(v,k,\lambda)_q$ design.
		For $U\in\left[ V\atop 1\right]$, the \emph{derived design of $\cD$ at $U$}
		is defined by
		\[
		\Der_U(\cD)
		=\bigl(V/U,\{B/U:B\in\cB,\ U\le B\}\bigr).
		\]
		For $H\in\left[ V\atop v-1\right]$, the \emph{residual design of $\cD$ in $H$}
		is defined by
		\[
		\Res_H(\cD)
		=\bigl(H,\{B\in\cB:B\le H\}\bigr).
		\]
	\end{definition}

	\begin{lemma}[{\cite{KiermaierLaue}}]
		\label{lem:derived-residual-basic}
		Let $1\le t\le k<v$. The derived design of a
		$t$-$(v,k,\lambda)_q$ design is a
		$(t-1)$-$(v-1,k-1,\lambda)_q$ design and its residual design
		is a $(t-1)$-$(v-1,k,\mu)_q$ design, where $\mu=\lambda\frac{\theta_{v-k}}{\theta_{k-t+1}}.$
	\end{lemma}

	\section{$q$-Analogs of $t\frac12$-designs}\label{3}
	In this section, we define $q$-analogs of $t\frac12$-designs.
	We study their parameters and basic constructions. Finally, we show that for $t\ge2$, every $q$-analog of a $t\frac{1}{2}$-design is a subspace
	$(t+1)$-design.

	\begin{definition}\label{def:compatible}
		Let $\cD=(V,\cB)$ be a $t$-$(v,k,\lambda)_q$ design.
		Fix $T\in\left[V\atop t\right]$ and $B\in\cB$.
		A flag $(x,A)$, where $x$ is a point and $A\in\cB$,
		is called a \emph{compatible flag} for $(T,B)$ if
		$x\in B, x\notin T, \langle T,x\rangle\le A.$
		Let $\alpha(T,B)$ be the number of flags compatible with $(T,B)$.
		
		The design $\cD$ is a \emph{$q$-analog of a $t\frac12$-design}
		if $\alpha(T,B)$ depends only on $\dim(T\cap B)$.
		Writing $\alpha(T,B)=\alpha_i$ when $\dim(T\cap B)=i$,
		we call $\cD$ a
		$t\frac12$-$(v,k,\lambda;\alpha_0,\ldots,\alpha_t)_q$ design.
	\end{definition}

	\begin{proposition}\label{thm:recurrence}
		Let $\cD=(V,\cB)$ be a
		$t\frac12$-$(v,k,\lambda;\alpha_0,\ldots,\alpha_t)_q$ design. Then
		\begin{equation}\label{eq:alpha-recurrence}
			\alpha_{i+1}
			=q^{i+1}\theta_{k-t}\lambda
			-\frac{\theta_{v-t+1}-\theta_{k-i}}{\theta_{k-i}}\alpha_i,
			\qquad 0\leq i\leq t-1.
		\end{equation}
	\end{proposition}
	
	\begin{proof}
		For $0\leq i\leq t-1$, fix a block $B\in\cB$ and a subspace $S\in\left[ V\atop t-1 \right]$
		with $\dim(S\cap B)=i$. Count the
		triples $(z,x,A)$ with $z\in V, x\in B\setminus S, A\in\cB$,
		$z\notin\langle S,x\rangle$ and $\langle S,x,z\rangle\leq A$. Choosing $x$ first gives
		$\theta_k-\theta_i$ possibilities. The $t$-subspace
		$\langle S,x\rangle$ lies in exactly $\lambda$ blocks of $\cD$, each containing
		$\theta_k-\theta_t$ choices for $z$. Thus the number of triples is
		\begin{equation}\label{eq:count-first}
			(\theta_k-\theta_i)(\theta_k-\theta_t)\lambda.
		\end{equation}
		
		Alternatively, choose $z$ first. Note that $x\notin\langle S,z\rangle$
		is equivalent to $z\notin\langle S,x\rangle$ for $x,z\notin S$. When $z$ is fixed, $(x,A)$ is a flag compatible with $(\left\langle S,z \right\rangle,B)$. Also note $\dim \left\langle S,B \right\rangle  =t-1+k-i$. 
		If $z\in\langle S,B\rangle$, then there are $\theta_{t+k-i-1}-\theta_{t-1}$ choices of $z$ and $\dim(\langle S,z\rangle\cap B)=i+1$. Each $z$ contributes $\alpha_{i+1}$ compatible flags $(x,A)$.
		 If
		$z\notin\langle S,B\rangle$, then there are $\theta_v-\theta_{t+k-i-1}$ choices of $z$ and $\dim\left( \left\langle S,z \right\rangle\cap B \right)=i. $
		Thus each such $z$ contributes
		$\alpha_i$ compatible flags $(x,A)$. 
		Consequently, using \eqref{eq:count-first},
		\begin{equation}\label{eq:count-second}
			(\theta_k-\theta_i)(\theta_k-\theta_t)\lambda
			=(\theta_{t+k-i-1}-\theta_{t-1})\alpha_{i+1}
			+(\theta_v-\theta_{t+k-i-1})\alpha_i.
		\end{equation}
		Direct computation gives
		\eqref{eq:alpha-recurrence}. 
	\end{proof}
	
	\subsection{Relation to subspace $(t+1)$-designs}
	
	\begin{lemma}\label{lem:tplusone}
		Every $(t+1)$-$(v,k,\lambda_{t+1})_q$ design is a $t\frac12$-$(v,k,\lambda_t;\alpha_0,\ldots,\alpha_t)_q$ design with
		\[
		\lambda_t=\lambda_{t+1}\frac{\theta_{v-t}}{\theta_{k-t}},
		\qquad
		\alpha_i=(\theta_k-\theta_i)\lambda_{t+1}
		\quad\bigl(0\le i\le t\bigr).
		\]
	\end{lemma}
	
	\begin{proof}
		The formula for $\lambda_t$ follows from Lemma
		\ref{lem:lower-design}. Fix $T\in\left[ V\atop t\right]$ and $B\in\cB$, where $(V,\cB)$ is a $(t+1)$-$(v,k,\lambda_{t+1})_q$ design. If $\dim(T\cap B)=i$, then $B$
		contains $\theta_k-\theta_i$ points outside $T$. Extending each such
		point $x$ spans a $(t+1)$-subspace $\langle T,x\rangle$
	 and this subspace lies in $\lambda_{t+1}$ blocks of $\cB$.
		Hence $\alpha(T,B)=(\theta_k-\theta_i)\lambda_{t+1}$.
	\end{proof}

	Lemma \ref{lem:tplusone} tells us that $q$-analogs of $(t+1)$-designs must be $q$-analogs of $t\frac{1}{2}$-designs. This leads to a natural question: when do $q$-analogs of $t\frac{1}{2}$-designs coincide with $q$-analogs of $(t+1)$-designs? Put differently, what precisely separates $q$-analogs of $(t+1)$-designs and $q$-analogs of $t\frac{1}{2}$-designs?
	
	Let $(V,\cB)$ be a $t\frac12$-$(v,k,\lambda;\alpha_0,\ldots,\alpha_t)_q$ design. By Lemma \ref{lem:tplusone}, we
	define the \emph{deviation parameters} by
	\begin{equation}\label{eq:epsilon-definition}
		\eps_i=\theta_{v-t}\alpha_i
		-(\theta_k-\theta_i)\theta_{k-t}\lambda,
		\qquad 0\leq i\leq t.
	\end{equation}
	From Proposition \ref{thm:recurrence}, substituting \eqref{eq:alpha-recurrence} into \eqref{eq:epsilon-definition}, we obtain
	\begin{equation}\label{eq:epsilon-recurrence}
		\eps_{i+1}
		=-\frac{\theta_{v-t+1}-\theta_{k-i}}{\theta_{k-i}}\eps_i,
		\qquad 0\leq i\leq t-1.
	\end{equation}
	
	\begin{lemma}\label{1}
	Let $t \ge 2$.	Every subspace $t$-design, viewed as a $q$-analog of a $(t-1)\frac{1}{2}$-design, has the deviation parameters $\eps_i=0$ for all $0\le i\le t-1.$
	\end{lemma}
	\begin{proof}
		Let $\cD$ be a subspace $t$-$(v,k,\lambda_t)_q$ design.
		By Lemma~\ref{lem:tplusone}, it is a $q$-analog of a
		$(t-1)\frac12$-design with
		\[
		\lambda_{t-1}
		=\lambda_t\frac{\theta_{v-t+1}}{\theta_{k-t+1}},
		\qquad
		\alpha_i=(\theta_k-\theta_i)\lambda_t
		\quad (0\le i\le t-1).
		\]
		Hence, for every $0\le i\le t-1$,
		\[
		\begin{aligned}
			\eps_i
			&=\theta_{v-t+1}\alpha_i
			-(\theta_k-\theta_i)\theta_{k-t+1}\lambda_{t-1}\\
			&=(\theta_k-\theta_i)
			\bigl(\theta_{v-t+1}\lambda_t
			-\theta_{k-t+1}\lambda_{t-1}\bigr)\\
			&=0.
		\end{aligned}
		\]
	\end{proof}

	\begin{proposition}\label{cor:tplusone-characterization}
		A $q$-analog of a $t\frac12$-design is a subspace $(t+1)$-design if and only if
		$\eps_i=0$ for some $0\leq i\leq t$.
	\end{proposition}
	
	\begin{proof}
		The necessity follows from	Lemma~\ref{1}. Conversely, let $\cD=(V,\cB)$ be a
		$t\frac12$-$(v,k,\lambda;\alpha_0,\ldots,\alpha_t)_q$ design. 
		 If
		$\eps_i=0$ for some $0\leq i\leq t$, then
		\eqref{eq:epsilon-recurrence} gives $\eps_t=0$.
		Fix a $t$-subspace $T$. For each $(t+1)$-subspace $U$ containing
		$T$, let $\lambda_U=\left| \{B\in\cB:U\leq B\}\right| $. Double counting the pairs
		$(U,B)$ with $T<U\leq B$ with $\dim U=t+1, B\in\cB$ gives
		\begin{equation}\label{eq:sum-lambda-U}
			\sum_{T<U}\lambda_U=\theta_{k-t}\lambda.
		\end{equation}
		For a block $B$ containing $T$, each $(t+1)$-subspace $U$ with $T<U\leq B$
		contains exactly $q^t$ points outside $T$, so
		$\alpha_t=q^t\sum_{T<U\leq B}\lambda_U$.
		Summing over the $\lambda$ blocks containing $T$, we obtain
		\begin{equation}\label{eq:sum-lambda-U-square}
			\lambda\alpha_t=q^t\sum_{B\in \cB}\sum_{T<U\le B}\lambda_{U}=q^t\sum_{T<U}\sum_{U\le B \in \cB}\lambda_{U}=q^t\sum_{T<U}\lambda_U^2.
		\end{equation}
		Combining
		\eqref{eq:epsilon-definition}, \eqref{eq:sum-lambda-U} and
		\eqref{eq:sum-lambda-U-square} gives
	\begingroup
	\allowdisplaybreaks[4]
	\begin{align*}
			\frac{\lambda}{q^t}\eps_t
			&=\frac{\lambda}{q^t}
			\left(
			\theta_{v-t}\alpha_t
			-(\theta_k-\theta_t)\theta_{k-t}\lambda
			\right)\\
			&=\theta_{v-t}\frac{\lambda\alpha_t}{q^t}
			-\lambda^2\theta_{k-t}^2\\
			&=\theta_{v-t}\sum_{T<U}\lambda_U^2
			-\left(\sum_{T<U}\lambda_U\right)^2\\
			&=\theta_{v-t}\sum_{T<U}\lambda_U^2
			-2\lambda\theta_{k-t}\sum_{T<U}\lambda_U
			+\frac{\lambda^2\theta_{k-t}^2}{\theta_{v-t}}
			\sum_{T<U}1\\
			&=\theta_{v-t}\sum_{T<U}
			\left(
			\lambda_U^2
			-2\frac{\lambda\theta_{k-t}}{\theta_{v-t}}\lambda_U
			+\frac{\lambda^2\theta_{k-t}^2}{\theta_{v-t}^2}
			\right)\\
			&=\theta_{v-t}\sum_{T<U}
			\left(
			\lambda_U-\lambda\frac{\theta_{k-t}}{\theta_{v-t}}
			\right)^2.
	\end{align*}
	\endgroup
		Since $\eps_t=0$, every $\lambda_U$ equals
		$\lambda\theta_{k-t}/\theta_{v-t}$. As $T$ is arbitrary, $\cD$ is a
		$(t+1)$-$(v,k,\lambda\theta_{k-t}/\theta_{v-t})_q$ design.
	\end{proof}
	
	A subspace $2$-$(v,k,\lambda)_q$ design gives an ordinary
	$2$-$(\theta_v,\theta_k,\lambda)$ design. The reason is as follows:
	the points are the $1$-subspaces of $V$.
	Each block $B$ is replaced by its point set $\left[ B\atop 1\right]$,
	which has size $\theta_k$.
	Any two distinct points span a unique $2$-subspace,
	so they lie in exactly $\lambda$ blocks. Similarly, it is natural to ask whether a $q$-analog of a $2\frac{1}{2}$-design is an ordinary $2\frac{1}{2}$-design. We first recall the relevant definitions.

 An ordinary $2$-$(n,d,\eta)$ design $(P,\cB)$ is a \emph{$2\frac12$-design} if, for every
$2$-subset $T$ and block $B$ of $\cB$, the
number of flags $(x,A)$ with $x\in B\setminus T$ and
$T\cup\{x\}\subseteq A$ depends only on $|T\cap B|$.

An ordinary $2$-$(n,d,\eta)$ design is called
\emph{symmetric} if it has exactly $n$ blocks.
In such a design, any two distinct blocks intersect
in exactly $\eta$ points.

We now recall the classification of ordinary
$2\frac12$-designs.
\begin{theorem}[{\cite[Theorem~4.7]{Neumaier1980}}]
	\label{thm:neumaier-classification}
	Every $2\frac12$-design is either a $3$-design or a multiple of a symmetric $2$-design.
\end{theorem}

	\begin{lemma}\label{221}
		A $q$-analog of a $2\frac{1}{2}$-design is not a  $2\frac{1}{2}$-design.
	\end{lemma}	
	\begin{proof}
		Let $\cD=(V,\cB)$ be a $2\frac{1}{2}$-$(v,k,\lambda;\alpha_0,\alpha_1,\alpha_2)_q$ design. Set $\widehat{\cD}=(\widehat{V},\widehat{\cB})$, where $\widehat{V}= \left[ V\atop 1\right] $ and $\widehat{\cB}=\left\lbrace  \widehat{B}=\left[ B\atop 1\right]: B\in\cB \right\rbrace  $.
			Thus $\widehat{\cD}$ is an ordinary
			$2$-$(\theta_v,\theta_k,\lambda)$ design.
			
			Suppose that $\widehat{\cD}$ is an ordinary
			$2\frac12$-design. 
			It cannot be a $3$-design.
			Indeed, $\cD$ is a subspace $2$-design and then three distinct collinear points lie in exactly
			$\lambda$ blocks, contradicting that
			an ordinary $3$-design with these parameters would have index $\lambda\frac{\theta_{k}-2}{\theta_{v}-2}<\lambda.$
		
			By Theorem \ref{thm:neumaier-classification},
			$\widehat{\cD}$ is therefore a multiple of a symmetric
			$2$-$(\theta_v,\theta_k,\nu)$ design.
			Any two distinct blocks of this symmetric design meet
			in exactly $\nu$ points.
			Since the blocks are point sets of $k$-subspaces, their intersection is a subspace of $V$ and thus
			$\nu=\theta_h$ for some $1\le h<k$.
		For the symmetric $2$-$(\theta_v,\theta_k,\nu)$ design, we have 
	$\theta_k(\theta_k-1)=\theta_h(\theta_v-1),$
			or equivalently,
			$\theta_k\theta_{k-1}=\theta_h\theta_{v-1}.$
			Rearranging this equality gives
			\[
			q^{k-h-1}(q^k-q-1)
			=q^{v-1}-q^{v-h-1}-1.
			\]
			Reduction modulo $q$ yields $h=k-1$.
			Hence $\theta_k=\theta_{v-1}$ and $k=v-1$.
			This contradicts $k\le v-2$ in Remark \ref{remark}.
		\end{proof}

	\subsection{Basic properties and constructions}
	
	In this section, we present some basic constructions of $q$-analogs of $t\frac{1}{2}$-designs such as the reduction constructions, the dual designs, derived and residual designs.
	\begin{lemma}\label{thm:lower-half-design}
		Let $t\geq 2$.	A $t\frac12$-$(v,k,\lambda;\alpha_0,\ldots,\alpha_t)_q$
	design is an $s\frac12$-$(v,k,\lambda_s;\alpha_{s,0},\ldots,\alpha_{s,s})_q$ design
		for every integer $1\le s\le t-1$ where
		\[\lambda_s=\lambda\frac{\left[ v-s\atop t-s\right]}
		{\left[ k-s\atop t-s\right]},\quad \alpha_{s,i}=\lambda_{s+1}\left(\theta_k-\theta_i\right).
		\]
	\end{lemma}
	
	\begin{proof}
		Let $\cD=(V,\cB)$ be a
		$t\frac12$-$(v,k,\lambda;\alpha_0,\ldots,\alpha_t)_q$ design.
		By Lemma~\ref{lem:lower-design}, $\cD$ is also an
		$(s+1)$-$(v,k,\lambda_{s+1})_q$ design for $1\le s\leq t-1$.
		
	 Fix $S\in\left[ V\atop s\right]$ and $B\in\cB$ and put
		$i=\dim(S\cap B)$.
		There are exactly
		$\theta_k-\theta_i$
		points $x\in B$ with $x\notin S$.
		For each such point, $\langle S,x\rangle$ has dimension
		$s+1$ and is therefore contained in exactly
		$\lambda_{s+1}$ blocks of $\cB$.
		Consequently, the number of flags compatible with $(S,B)$ is
		\[
		\alpha_{s,i}(S,B)
		=
		\lambda_{s+1}\left(\theta_k-\theta_i\right).
		\]
	\end{proof}

To determine the parameters of the dual designs, we introduce a lemma and move the proof to the appendix.
		\begin{lemma}\label{pair}
		Let $H_1,H_2,B_1,B_2$ be subspaces of $V$ such that
		\[
		\dim H_1=\dim H_2,\qquad\dim B_1=\dim B_2,
		\qquad
		\dim(H_1\cap B_1)=\dim(H_2\cap B_2).
		\]
		For $i=1,2$, define
		\[
		\mathcal C_i=\{Z\le V:Z\oplus H_i=V\},
		\qquad
		\mathcal F_i=\{Z\cap B_i:Z\in\mathcal C_i\}.
		\]
		Then there exists $g\in\operatorname{GL}(V)$ such that
		$g(H_1)=H_2$ and $g(B_1)=B_2$.
		The map $Z\mapsto g(Z)$ is a bijection from
		$\mathcal C_1$ to $\mathcal C_2$ and
		$g(\mathcal F_1)=\mathcal F_2$.
	\end{lemma}

	\begin{theorem}\label{thm:half-design-duality}
		Let $\mathcal D=(V,\cB)$
		be a $t\frac12$-$(v,k,\lambda;
		\alpha_0,\ldots,\alpha_t)_q$ design.
		Then its dual design $\mathcal D^\perp$ is a
		$t\frac12$-$(v,v-k,\lambda^\perp;
		\alpha^\perp_0,\ldots,\alpha^\perp_t)_q$ design with $\lambda^\perp
		=
		\lambda
		\frac{\genfrac{[}{]}{0pt}{}{v-k}{t}}
		{\genfrac{[}{]}{0pt}{}{k}{t}}$ and
		\[
		\alpha_i^\perp
		=
		\lambda^\perp\frac{\theta_{v-k-t}}{\theta_{v-t}}(\theta_{v-k}-\theta_i)
		+
		(-1)^t
		q^{\,v-(t+2)k+\binom{t}{2}+i(v-t+1)}
		\left(
		\alpha_{t-i}-\lambda\frac{\theta_{k-t}}{\theta_{v-t}}(\theta_k-\theta_{t-i})
		\right).
		\]
	\end{theorem}
	
	\begin{proof}
		From Lemma \ref{lem:lower-design}, we know that
		$	\lambda^\perp
		=
		\lambda
		\frac{\genfrac{[}{]}{0pt}{}{v-k}{t}}
		{\genfrac{[}{]}{0pt}{}{k}{t}}.$ For every $k$-subspace $A\le V$,
		define $w(A)=\mathbf 1_{\mathcal B}(A)-\rho,$
		where
		\[
		\mathbf 1_{\mathcal B}(A)=
		\begin{cases}
			1, & A\in\mathcal B,\\
			0, & A\notin\mathcal B,
		\end{cases}
		\qquad
		\rho=\frac{\lambda}{\genfrac{[}{]}{0pt}{}{v-t}{k-t}}.
		\] 
		Let $X$ be a $s$-subspace with $s\le t$, Lemma \ref{lem:lower-design} gives
		\begin{equation}\label{wa}
		\sum_{\substack{X\le A\\\dim A=k}}w(A)
		=
		\lambda
		\frac{\genfrac{[}{]}{0pt}{}{v-s}{t-s}}
		{\genfrac{[}{]}{0pt}{}{k-s}{t-s}}
		-
		\rho\genfrac{[}{]}{0pt}{}{v-s}{k-s}
		=0.	
		\end{equation}

		Fix $B\in\mathcal B$. Counting points and interchanging sums yield
		\[
		\sum_{\substack{ X\le A\\\dim A=k}}
		w(A)\theta_{\dim(A\cap B)}
		=
		\sum_{\substack{X\le A\\\dim A=k}}
		\sum_{\substack{p\in A\cap B}}w(A)
		=
		\sum_{\substack{p\in B}}
		\sum_{\substack{\left\langle X,p\right\rangle \le A\\\dim A=k}}w(A).
		\]
		If $\dim\left\langle X,p\right\rangle \le t$, then the inner sum is zero by \eqref{wa}. So we only need consider the case that
		 $\dim  X =t,p\notin X.$ Let $j=\dim(X\cap B)$. Then
		\[
		\begin{aligned}
			\sum_{\substack{X\le A\\\dim A=k}}
			w(A)\theta_{\dim(A\cap B)}
			&=
			\sum_{\substack{p\in B\\ p\notin X}}
			\ \sum_{\substack{\left\langle X,p\right\rangle \le A\\\dim A=k}}
			\bigl(\mathbf 1_{\mathcal B}(A)-\rho\bigr)\\
			&=
			\alpha_j
			-
			\rho(\theta_k-\theta_j)
			\genfrac{[}{]}{0pt}{}{v-t-1}{k-t-1}\\
			&=
			\alpha_j
			-
			\lambda(\theta_k-\theta_j)
			\frac{\theta_{k-t}}{\theta_{v-t}}
			=
			\frac{\eps_j}{\theta_{v-t}}.
		\end{aligned}
		\]
		Here the definition of $\eps_j$ is
		\eqref{eq:epsilon-definition}. Consequently,
		\begin{equation}\label{eq:duality-weighted-count}
			\theta_{v-t}
			\sum_{\substack{X\le A\\\dim A=k}}
			w(A)\theta_{\dim(A\cap B)}
			=
			\begin{cases}
				0,&\text{if } \dim X<t,\\
				\eps_{\dim(X\cap B)},&\text{if }\dim X=t.
			\end{cases}
		\end{equation}
		
		By the dual form of Weisner's theorem applied to the
		subspace lattice of $A$
		(see \cite[pp.~351--352]{Rota1964}), for every subspace $H$, we have
		\begin{equation}\label{eq:duality-containment}
			\mathbf1_{H}(A)
			=
			\sum_{\substack{X\le A\\X\cap H=\{0\}}}
			(-1)^{\dim X}
			q^{\binom{\dim X}{2}-(k-1)\dim X}.
		\end{equation}
		Here $\mathbf1_H(A)=1$ if $A\le H$ and $0$ otherwise.
		
		Now fix a $t$-subspace $T$ and let $i=\dim(T\cap B^\perp).$
		Then
		\[
		\dim(T^{\perp}\cap B)
		=
		v-\dim(T+B^\perp)
		=
		v-\bigl(t+v-k-i\bigr)
		=
		k-t+i.
		\]
		Using \eqref{eq:duality-containment} and interchanging the sums,
		we obtain
		\begin{equation}\label{waa}
			\begin{aligned}
			\sum_{\substack{A\le T^{\perp}\\\dim A=k}}w(A)
			&=\sum_{\substack{A\le V\\\dim A=k}}w(A)\mathbf1_{T^{\perp}}(A)\\
			&=\sum_{\substack{A\le V\\\dim A=k}}w(A)\sum_{\substack{X\le A\\X\cap T^{\perp}=\{0\}}}
			(-1)^{\dim X}
			q^{\binom{\dim X}{2}-(k-1)\dim X}\\
			&=\sum_{\substack{X\le V\\X\cap T^{\perp}=\{0\}}}
			(-1)^{\dim X}
			q^{\binom{\dim X}{2}-(k-1)\dim X}\sum_{\substack{X\le A\\ \dim A=k}}w(A).
		\end{aligned}	
		\end{equation}

		Since $X\cap T^{\perp}=\{0\}$, $\dim X+\dim T^{\perp}=\dim\langle X,T^{\perp}\rangle\le v$. Combining with $\dim T^{\perp}= v-t$, we obtain $\dim X\le t$. Applying \eqref{wa} and \eqref{waa} gives
		\begin{equation}\label{waaa}
			\sum_{\substack{A\le T^{\perp}\\\dim A=k}}w(A)=0.
		\end{equation}
		We know that $T\le A^\perp$ if and only if $A\le T^{\perp}$. Thus
		\[
		\alpha^{\perp}(T,B^\perp)
		=
		\sum_{\substack{A\le T^{\perp}\\\dim A=k}}
		\mathbf1_{\cB}(A)
		\bigl(
		\theta_{\dim(A^\perp\cap B^\perp)}-\theta_i
		\bigr)=\sum_{\substack{A\le T^{\perp}\\\dim A=k}}
		(w(A)+\rho)
		\bigl(
		\theta_{\dim(A^\perp\cap B^\perp)}-\theta_i
		\bigr).
		\]
		For $p\notin T$, we have
		$\dim(T^{\perp}\cap p^\perp)=v-t-1$. Hence
		\[
		\begin{aligned}
			\rho
			\sum_{\substack{A\le T^{\perp}\\\dim A=k}}
			\bigl(
			\theta_{\dim(A^\perp\cap B^\perp)}-\theta_i
			\bigr)
			&=
			\rho
			\sum_{\substack{p\in B^\perp\\ p\notin T}}
			\ \sum_{\substack{A\le T^{\perp}\cap p^\perp\\\dim A=k}}1\\
			&=
			\rho(\theta_{v-k}-\theta_i)
			\genfrac{[}{]}{0pt}{}{v-t-1}{k}\\
			&=
			\rho\genfrac{[}{]}{0pt}{}{v-t}{k}
			\frac{\theta_{v-k-t}}{\theta_{v-t}}(\theta_{v-k}-\theta_i)\\
			&=
			\lambda^\perp
			\frac{\theta_{v-k-t}}{\theta_{v-t}}
			(\theta_{v-k}-\theta_i).
		\end{aligned}
		\]
		Moreover,
		\[
		\dim(A^\perp\cap B^\perp)
		=v-2k+\dim(A\cap B),\quad
		\theta_{\dim(A^\perp\cap B^\perp)}-\theta_i
		=
		q^{v-2k}\theta_{\dim(A\cap B)}
		+\frac{q^{v-2k}-q^i}{q-1}.
		\]
		Therefore,
		\begin{equation}\label{eq:duality-centred-count}
			\begin{aligned}
				\theta_{v-t}\alpha^{\perp}(T,B^\perp)
				-\lambda^\perp\theta_{v-k-t}
				(\theta_{v-k}-\theta_i)
				&=
				\theta_{v-t}
				\sum_{\substack{A\le T^{\perp}\\\dim A=k}}
				w(A)
				\bigl(
				\theta_{\dim(A^\perp\cap B^\perp)}-\theta_i
				\bigr)\\
				&=\theta_{v-t}
				\sum_{\substack{A\le T^{\perp}\\\dim A=k}}
				w(A)
				\bigl(
				\theta_{\dim(A^\perp\cap B^\perp)}
				\bigr)-\theta_{v-t}
				\sum_{\substack{A\le T^{\perp}\\\dim A=k}}
				w(A)\theta_i\\
				&\overset{\eqref{waaa}}{=}
				q^{v-2k}\theta_{v-t}
				\sum_{\substack{A\le T^{\perp}\\\dim A=k}}
				w(A)\theta_{\dim(A\cap B)}.
			\end{aligned}
		\end{equation}
		
		Using \eqref{eq:duality-containment} and interchanging sums,
		\[
		\begin{aligned}
			\theta_{v-t}
			\sum_{\substack{A\le T^{\perp}\\\dim A=k}}
			w(A)\theta_{\dim(A\cap B)}
			&=\theta_{v-t}
			\sum_{\substack{A\le V\\\dim A=k}}
			w(A)\theta_{\dim(A\cap B)}\mathbf1_{T^{\perp}}(A)\\
			&=
			\theta_{v-t}
			\sum_{\substack{A\le V\\\dim A=k}}
			w(A)\theta_{\dim(A\cap B)}
			\sum_{\substack{X\le A\\X\cap T^{\perp}=\{0\}}}
			(-1)^{\dim X}
			q^{\binom{\dim X}{2}-(k-1)\dim X}\\
			&=
			\sum_{\substack{X\le V\\X\cap T^{\perp}=\{0\}}}
			(-1)^{\dim X}
			q^{\binom{\dim X}{2}-(k-1)\dim X}
			\left(
			\theta_{v-t}
			\sum_{\substack{ X\le A\\\dim A=k}}
			w(A)\theta_{\dim(A\cap B)}
			\right)\\
			&=
			(-1)^tq^{\binom t2-(k-1)t}
			\sum_{X\oplus T^{\perp}=V}\eps_{\dim(X\cap B)}.
		\end{aligned}
		\]
		The last equality follows from \eqref{eq:duality-weighted-count}, since only those $X$ with $\dim X=t$ contribute to the sum. Thus
		\begin{equation}\label{eq:duality-complement-sum}
			\theta_{v-t}\alpha^{\perp}(T,B^\perp)
			-\lambda^\perp\theta_{v-k-t}
			(\theta_{v-k}-\theta_i)\\
			=
			(-1)^tq^{\,v-(t+2)k+\binom t2+t}
			\sum_{X\oplus T^{\perp}=V}\eps_{\dim(X\cap B)}.
		\end{equation}
		By Lemma \ref{pair}, \eqref{eq:duality-complement-sum} depends only on $i$.
		Therefore $\mathcal D^\perp$ is a $t\frac12$-design. The detailed calculation is given in
		Appendix~\ref{app:duality}.
	\end{proof}
	
	\begin{remark}
		The duality theorem above is proved for simple designs.
		The same result holds for non-simple designs when
		blocks are counted with multiplicity.
		Each dual block $B^\perp$ has the same multiplicity as $B$.
		In the proof, the block indicator is replaced by
		the block multiplicity function.
	\end{remark}

	We next study the derived and residual designs of
$q$-analogs of $t\frac12$-designs.

\begin{theorem}\label{thm:derived-residual-half}
	Let $\cD=(V,\cB)$ be a
	$t\frac12$-$(v,k,\lambda;\alpha_0,\ldots,\alpha_t)_q$ design with
	$t\geq 2$.
	\begin{enumerate}[label=\textup{(\roman*)}]
		\item For every $U\in\left[ V\atop 1\right] $, the derived design $\Der_U(\cD)$ is a
		$(t-1)\frac12$-$(v-1,k-1,\lambda;
		\alpha^{\Der}_0,\ldots,\alpha^{\Der}_{t-1})_q$ design with
\begin{equation}\label{eq:derived-alpha}
		\alpha_i^{\Der}=\frac{\alpha_{i+1}}q,\qquad
	\eps_i^{\Der}=\frac{\eps_{i+1}}q,
\end{equation}
		for $0\leq i\leq t-1$.
		
		\item For every $H\in\left[ V\atop v-1\right] $, $\Res_H(\cD)$ is a $(t-1)\frac12$-$(v-1,k,\mu;
		\alpha^{\Res}_0,\ldots,\alpha^{\Res}_{t-1})_q$ design with $\mu=\lambda\frac{\theta_{v-k}}{\theta_{k-t+1}}$ and
		\begin{equation}\label{eq:residual-alpha}
			\alpha_i^{\Res}=(\theta_k-\theta_i)\lambda-q^{v-k}\alpha_i,\quad
			\eps_i^{\Res}=-q^{v-k}\eps_i,
		\end{equation}
		for $0\leq i\leq t-1$.
	\end{enumerate}
\end{theorem}

\begin{proof}
	The derived and residual designs are subspace $(t-1)$-designs with the stated parameters by Lemma \ref{lem:derived-residual-basic}.
	
	For \textup{(i)}, fix a $U\in\left[ V\atop 1\right] $ and let $\pi:V\to V/U$ be the
	canonical projection. Take a $(t-1)$-subspace $T'\leq V/U$ and a
	block $B'=B/U$ of $\Der_U(\cD)$ with $\dim(T'\cap B')=i$.
	Then $T=\pi^{-1}(T')$ has dimension $t$ and
	$\dim(T\cap B)=i+1$. Let $\cF$ and $\cF'$ be the compatible-flag
	sets associated with $(T,B)$ and $(T',B')$, respectively. Define
	\[
	\begin{aligned}
		\Phi:\cF&\longrightarrow\cF',\\
		(x,A)&\longmapsto(\pi(x),A/U).
	\end{aligned}
	\]
	For each
	$(x',A')\in\cF'$, since $x'\notin T'$, the inverse image $X=\pi^{-1}(x')$ is a
	$2$-subspace containing $U$ with $X\cap T=U$. Its $q$ points other
	than $U$ give precisely the preimages of $(x',A')$. Thus $\Phi$ is
	$q$-to-$1$ and $\alpha_i^{\Der}=\frac{\alpha_{i+1}}q$. Since
	$q(\theta_{k-1}-\theta_i)=\theta_k-\theta_{i+1}$, substitution
	into the deviation formula in \eqref{eq:epsilon-definition} gives
	\[
	\eps_i^{\Der}
	=\theta_{v-t}\frac{\alpha_{i+1}}q
	-(\theta_{k-1}-\theta_i)\theta_{k-t}\lambda
	=\frac{\eps_{i+1}}q.
	\]
	
	For \textup{(ii)}, fix a $H\in\left[ V\atop v-1\right] $, a $(t-1)$-subspace
	$S\leq H$ and a block $B\leq H$ with $\dim(S\cap B)=i$. Let
	$\mathcal{E}$ consist of the pairs $(x,A)$ with $x$ a point
	of $B$ outside $S$, $A\in\cB$ and $\langle S,x\rangle\leq A$.
	Each of the $\theta_k-\theta_i$ choices for $x$ determines a
	$t$-subspace contained in $\lambda$ blocks, so
	\begin{equation}\label{eq:F-all}
		|\mathcal{E}|=(\theta_k-\theta_i)\lambda.
	\end{equation}
	The pairs with $A\leq H$ are precisely the compatible flags in the
	residual design. To count the remaining pairs, let $\cX$ consist of
	the triples $(y,x,A)$ with $(x,A)\in\mathcal{E}$,
	$A\nleq H$ and $y$ a point of $A$ outside $H$. Each such $A$
	contains $q^{k-1}$ points outside $H$, giving
	\begin{equation}\label{eq1}
		|\cX|=q^{k-1}
		\left| \{(x,A)\in\mathcal{E}:A\nleq H\}\right| .
	\end{equation}
	Conversely, for a fixed point $y\nleq H$, the $t$-subspace
	$T_y=\langle S,y\rangle$ satisfies $T_y\cap H=S$ and
	$\dim(T_y\cap B)=i$. The $\alpha_i$ compatible flags with $(T_y,B)$
	are exactly the choices for $(x,A)$ in $\cX$. Since there are
	$q^{v-1}$ choices for $y$,
	\begin{equation}\label{eq2}
		|\cX|=q^{v-1}\alpha_i.
	\end{equation}
	Comparing \eqref{eq1} and \eqref{eq2} and subtracting the number
	of pairs with $A\nleq H$ from \eqref{eq:F-all} proves
	\[\alpha_i^{\Res}=(\theta_k-\theta_i)\lambda-q^{v-k}\alpha_i.\]
	 Finally,
	$\theta_{k-t+1}\mu=\theta_{v-k}\lambda$ and
	$\theta_{v-t}-\theta_{v-k}=q^{v-k}\theta_{k-t}$, substitution
	into the deviation formula in \eqref{eq:epsilon-definition} gives
	\[
		\eps_i^{\Res}
		=\theta_{v-t}\bigl((\theta_k-\theta_i)\lambda
		-q^{v-k}\alpha_i\bigr)
		-(\theta_k-\theta_i)\theta_{v-k}\lambda
		=-q^{v-k}\eps_i.
	\]
\end{proof}

\begin{corollary}\label{cor:derived-residual-t-design}
	Let $\cD$ be a $q$-analog of a $t\frac12$-design with $2\leq t<k<v$.
	If some derived or residual design of $\cD$ is a subspace
	$t$-design, then $\cD$ is a subspace $(t+1)$-design.
\end{corollary}

\begin{proof}
By Lemma \ref{1}, the deviation parameters of a subspace $t$-design, viewed as a
	$q$-analog of a $(t-1)\frac12$-design, vanish for $0\leq i\leq t-1$.
	By \eqref{eq:derived-alpha} or \eqref{eq:residual-alpha},
	at least one deviation parameter of $\cD$ equals $0$. The result follows from Proposition
	\ref{cor:tplusone-characterization}.
\end{proof}

	\subsection{Proof of Theorem \ref{thm:q-t-half-classification}}

We first prove the case $t=2$ and use derived designs to prove the general case.
\begin{lemma}\label{lem:q-twohalf-classification}
	Every $q$-analog of a $2\frac12$-design is a
	subspace $3$-design.
\end{lemma}

\begin{proof}
	Let $\cD=(V,\cB)$ be a
	$2\frac12$-$(v,k,\lambda;\alpha_0,\alpha_1,\alpha_2)_q$
	design.
	Put $r=\lambda\frac{\theta_{v-1}}{\theta_{k-1}},
	\delta=\alpha_0-\alpha_1-\lambda.$
	Thus every point lies in exactly $r$ blocks.
	
	We first show that $\delta\ne0$.
	Suppose that $\delta=0$.
	Replace each block $B$ by its point set
	$\widehat B=\left[ B\atop 1\right]$.
	This gives an ordinary
	$2$-$(\theta_v,\theta_k,\lambda)$ design
	$\widehat{\cD}=(\widehat{V},\widehat{\cB})$.
	
	Let $T=\{u,w\}$ be a two-element set of points and put
	$S=\langle u,w\rangle$.
	For a block $B \in \cB$, define
	\[
	\widehat{\alpha}(T,\widehat B)
	=
	\bigl|\{
	(x,\widehat A):
	A\in\cB,\ 
	x\in\widehat B\setminus T,\ 
	T\cup\{x\}\subseteq\widehat A
	\}\bigr|.
	\]
	Put $i=\dim(S\cap B),
	j=|T\cap\widehat B|.$
	We separate the flags counted by
	$\widehat{\alpha}(T,\widehat B)$ according to whether
	$x\in S$.
	The flags with $x\notin S$ are exactly the compatible
	flags for $(S,B)$, so their number is $\alpha_i$.
	For the remaining flags, $x$ is a point of $S\cap B$
	that does not belong to $T$.
	There are $\theta_i-j$ such points.
	For each of them, the condition
	$T\cup\{x\}\subseteq\widehat A$ is equivalent to $S\le A$.
	Exactly $\lambda$ blocks contain $S$.
	Therefore,
	\[
	\widehat{\alpha}(T,\widehat B)
	=\alpha_i+(\theta_i-j)\lambda.
	\]
	
	If $j=0$, neither $u$ nor $w$ lies in $B$.
	Then $i=0$ or $1$ and the corresponding counts are
	$\alpha_0$ and $\alpha_1+\lambda$.
	Since $\alpha_0=\alpha_1+\lambda$, both counts equal
	$\alpha_0$.
	
	If $j=1$, then $i=1$.
	Hence
	$
	\widehat{\alpha}(T,\widehat B)
	=\alpha_1+(\theta_1-1)\lambda
	=\alpha_1.
$
	
	If $j=2$, then $S\le B$ and $i=2$.
	Hence
	$
	\widehat{\alpha}(T,\widehat B)
	=\alpha_2+(\theta_2-2)\lambda
	=\alpha_2+(q-1)\lambda.
	$
	
	Thus,
	\[
	\widehat{\alpha}(T,\widehat B)
	=
	\begin{cases}
		\alpha_0,
		&\text{if } |T\cap\widehat B|=0,\\
		\alpha_1,
		&\text{if }|T\cap\widehat B|=1,\\
		\alpha_2+(q-1)\lambda,
		&\text{if }|T\cap\widehat B|=2.
	\end{cases}
	\]
	Therefore, $\widehat{\cD}$ is an ordinary $2\frac12$-design.
	This contradicts Lemma~\ref{221} and thus $\delta \ne 0$.
	
	We next show that every $3$-subspace lies in the same number of blocks of $\cB$. Now fix a $2$-subspace $T$ and a point $a\notin T$.
	Let $z$ be the number of blocks containing $\langle T,a\rangle$.
	For $i=0,1,2$, let $n_i$ be the number of blocks $B$
	such that $a\in B$ and $\dim(T\cap B)=i$.
	Then $n_2=z,n_0+n_1+n_2=r.$
	
	Counting pairs $(y,B)$ with $y\in T$,
	 $B\in \cB$ and $a,y \in B$ gives $n_1+(q+1)n_2=(q+1)\lambda.$
	Consequently,
	\begin{equation}\label{n}
			n_1=(q+1)(\lambda-z),
		\qquad
		n_0=r-(q+1)\lambda+qz.
	\end{equation}

	Count triples $(x,A,B)$ with $A,B\in\cB$,
	$T\le A$, $a\in B$ and $x\in A\cap B$.
	Choose $A$ and $x$ first.
	There are $z$ choices for $A$ containing $a$.
	For each such $A$, the choice $x=a$ gives $r$ choices for $B$.
	Each other point of $A$ gives $\lambda$ choices.
If $a\notin A$, we have $\lambda-z$  blocks $A \in \cB$ containing $T$.
	Every point of $A$ gives $\lambda$ choices for $B$.
	Thus the number of triples is
	\[
	z\bigl(r+(\theta_k-1)\lambda\bigr)
	+(\lambda-z)\theta_k\lambda
	=(r-\lambda)z+\theta_k\lambda^2.
	\]
	
	Alternatively, choose $B$ first.
	If $\dim(T\cap B)=i$, the points $x\notin T$
	contribute $\alpha_i$ choices for $(x,A)$.
	The points $x\in T\cap B$ contribute
	$\theta_i\lambda$ further choices.
	Hence
	\[
	(r-\lambda)z+\theta_k\lambda^2
	=n_0\alpha_0+n_1(\alpha_1+\lambda)
	+n_2\bigl(\alpha_2+(q+1)\lambda\bigr).
	\]
	Substituting the expressions for $n_i$ in \eqref{n} gives
	\begin{equation}\label{z}
			\bigl(q\alpha_0-(q+1)\alpha_1+\alpha_2-r+\lambda\bigr)z
		=\theta_k\lambda^2-r\alpha_0+(q+1)\lambda\delta.
	\end{equation}

	For $t=2$, the recurrence \eqref{eq:alpha-recurrence} gives
	\[
		\alpha_1
		=q\theta_{k-2}\lambda
		-\frac{\theta_{v-1}-\theta_k}{\theta_k}\alpha_0,\quad
		\alpha_2
		=q^2\theta_{k-2}\lambda
		-\frac{\theta_{v-1}-\theta_{k-1}}{\theta_{k-1}}\alpha_1.
	\]
	We obtain
		$\delta
		=\alpha_0-\alpha_1-\lambda
		=\frac{\theta_{v-1}}{\theta_k}\alpha_0
		-\theta_{k-1}\lambda.$
	Hence \begin{equation}\label{the}
	\frac{\theta_{v-1}}{\theta_{k-1}}\alpha_0
	=
	\frac{\theta_k}{\theta_{k-1}}\delta+\theta_k\lambda.	
	\end{equation}

	We first simplify the coefficient of $z$ in \eqref{z}.
	Put $C=q\alpha_0-(q+1)\alpha_1+\alpha_2-r+\lambda.$
	Substituting the expressions for $\alpha_2$ and $r$ gives
	\[
	\begin{aligned}
		C
		&=q\alpha_0
		-\left(q+\frac{\theta_{v-1}}{\theta_{k-1}}\right)\alpha_1
		+\left(q^2\theta_{k-2}+1
		-\frac{\theta_{v-1}}{\theta_{k-1}}\right)\lambda\\
		&=q(\alpha_0-\alpha_1)
		+(q^2\theta_{k-2}+1)\lambda
		-\frac{\theta_{v-1}}{\theta_{k-1}}(\alpha_1+\lambda)\\
		&=q(\delta+\lambda)
		+(q^2\theta_{k-2}+1)\lambda
		-\frac{\theta_{v-1}}{\theta_{k-1}}(\alpha_0-\delta)\\
		&=\left(q+\frac{\theta_{v-1}}{\theta_{k-1}}\right)\delta
		+\theta_k\lambda
		-\frac{\theta_{v-1}}{\theta_{k-1}}\alpha_0\\
		&\overset{\eqref{the}}{=}\left(q+\frac{\theta_{v-1}}{\theta_{k-1}}\right)\delta
		+\theta_k\lambda
		-\left(
		\frac{\theta_k}{\theta_{k-1}}\delta+\theta_k\lambda
		\right)\\
		&=\frac{q\theta_{k-1}+\theta_{v-1}-\theta_k}
		{\theta_{k-1}}\delta\\
		&=\frac{q\theta_{v-2}}{\theta_{k-1}}\delta.
	\end{aligned}
	\]
	
	Similarly, the right-hand side of \eqref{z} becomes
	\[
	\begin{aligned}
		&\theta_k\lambda^2-r\alpha_0+(q+1)\lambda\delta\\
		&\quad=
		\theta_k\lambda^2
		-\lambda\frac{\theta_{v-1}}{\theta_{k-1}}\alpha_0
		+(q+1)\lambda\delta\\
		&\quad=
		\theta_k\lambda^2
		-\lambda\left(
		\frac{\theta_k}{\theta_{k-1}}\delta+\theta_k\lambda
		\right)
		+(q+1)\lambda\delta\\
		&\quad=
		\frac{q\lambda\theta_{k-2}}{\theta_{k-1}}\delta.
	\end{aligned}
	\]
	Therefore, $\frac{q\theta_{v-2}\delta}{\theta_{k-1}}z
	=
	\frac{q\lambda\theta_{k-2}\delta}{\theta_{k-1}},$
	or equivalently, $\frac{q\delta}{\theta_{k-1}}
	\left(\theta_{v-2}z-\lambda\theta_{k-2}\right)=0.$
	Since $\delta\ne0$, we obtain $z=\lambda\frac{\theta_{k-2}}{\theta_{v-2}}.$
	Every $3$-subspace can be written as $\langle T,a\rangle$, where $T \in \left[V \atop 2 \right] $ and $a \notin T$. 
	Therefore $\cD$ is a
	$3$-$(v,k,\lambda\theta_{k-2}/\theta_{v-2})_q$ design.
\end{proof}

\begin{proof}[Proof of Theorem \ref{thm:q-t-half-classification}]
	Let $\cD=(V,\cB)$ be a
	$t\frac12$-$(v,k,\lambda;\alpha_0,\ldots,\alpha_t)_q$
	design.
	We proceed by induction on $t$.
	The case $t=2$ follows from
	Lemma~\ref{lem:q-twohalf-classification}.
	Suppose that $t\ge3$ and that the result holds for $t-1$.
	
	Fix a point $P$.
	By \cref{thm:derived-residual-half}, the derived design
	$\Der(\cD)$ at $P$ is a $q$-analog of a
	$(t-1)\frac12$-design.
	Its ambient dimension is $v-1$ and its block dimension is $k-1$.
	The induction hypothesis shows that $\Der_P(\cD)$
	is a subspace $t$-design.
	Hence Corollary \ref{cor:derived-residual-t-design} implies that
	$\cD$ is a subspace $(t+1)$-design.
\end{proof}

	\section{\texorpdfstring{$q$-Analogs of $1\frac12$-designs}{q-Analogs of One-and-a-Half-Designs}}
	\label{4}
 
 By Theorem~\ref{thm:q-t-half-classification},
 every $q$-analog of a $t\frac12$-design with $t\ge2$
 is a subspace $(t+1)$-design.
 We therefore turn to the case $t=1$.
 We first introduce a flag count that excludes the distinguished block.
 We then establish basic properties and give several constructions. These constructions use spreads, designs in
 polar spaces and field reduction.
\subsection{Basic properties}	
	\begin{definition}\label{def:onehalf-excluded}
		Let $\cD=(V,\cB)$ be a $1$-$(v,k,\lambda)_q$ design. For a point
		$a\in V $ and a block $B\in\cB$, put
		\[
		f(a,B)=\left| \{(x,A):x\in B,\ x\ne a,\
		A\in\cB,\ A\ne B,\ \langle a,x\rangle\le A\}\right| .
		\]
		We call $\cD=(V,\cB)$ a $1\frac12$-$(v,k,\lambda;\alpha,\beta)_q$ design
		if $f(a,B)=\alpha$ when $a\notin B$ and $f(a,B)=\beta$ when $a\in B$.
	\end{definition}
	
	\begin{remark}\label{rem:parameter-conversion}
	Under the convention of Definition \ref{def:compatible}, the parameters are
		$\alpha_0=\alpha$ and $\alpha_1=\beta+\theta_k-1$. The additional
		$\theta_k-1$ flags are precisely those with $A=B$.
	\end{remark}
	We recall the definition of ordinary $1\frac12$-designs in \cite{Neumaier1980}
	and explain their relation to $q$-analogs of
	$1\frac12$-designs.
	\begin{definition}
		Let $\cD=(P,\cB)$ be an ordinary $1$-$(n,d,r)$ design.
		For a point $a\in P$ and a block $B\in\cB$, define
		\[
		s(a,B)=\left| \{(x,A):x\in B,\ x\ne a,\
		A\in\cB,\ A\ne B,\ \left\lbrace  a,x\right\rbrace \subseteq A\}\right| .
		\]
		We call $\cD=(P,\cB)$ a
		$1\frac12$-$(n,d,r;\alpha,\beta)$ design if $s(a,B)=\alpha$ when $a\notin B$ and $s(a,B)=\beta$ when $a\in B$.
	\end{definition}
		\begin{theorem}\label{thm:q-half-to-classical}
		Let $\cD=(V,\cB)$ be a
		$1\frac12$-$(v,k,\lambda;\alpha,\beta)_q$ design. Put
		$\mathcal P=\left[ V\atop 1\right]$ and $\widehat B=\left[ B\atop 1\right]$ for
		$B\in\cB$ and let $\widehat{\cB}=(\widehat B)_{B\in\cB}$, with
		multiplicities preserved. Then
		$\widehat{\cD}=(\mathcal P,\widehat{\cB})$ is an ordinary
		$1\frac12$-$(\theta_v,\theta_k,\lambda;\alpha,\beta)$ design. 
	\end{theorem}
	
	\begin{proof}
		Each $\widehat B$ has $\theta_k$ points and every point belongs to
		$\lambda$ blocks. For distinct points $a$ and $x$ in $\mathcal P$, the condition
		$\{a,x\}\subseteq\widehat A$ is equivalent to
		$\langle a,x\rangle\le A$. Thus the ordinary flag counts coincide
		with those in Definition \ref{def:onehalf-excluded}.
	\end{proof}

	\begin{lemma}\label{lem:onehalf-parameters}
		Let $\cD=(V,\cB)$ be a
		$1\frac12$-$(v,k,\lambda;\alpha,\beta)_q$ design with $b$ blocks,
		and put $n=\lambda+\theta_k+\beta-\alpha-1$. Then the following hold:
		\begin{enumerate}
			\item[\rm(i)] $b\theta_k=\lambda\theta_v,
			\alpha\theta_v=\theta_k(\theta_k\lambda-n).$ In particular, if $\alpha>0$, then
			$\theta_v=\theta_k(\theta_k\lambda-n)/\alpha$ and
			$b=\lambda(\theta_k\lambda-n)/\alpha$.
			\item[\rm(ii)] $\alpha\ge\theta_k(\lambda-n)$ and equality holds if and only if $\cD$ is a subspace $2$-design.
			 \end{enumerate}
		
	\end{lemma}
	
\begin{proof}
	\begin{enumerate}
	\item[\rm(i)] Counting point--block incidences gives
	$
	b\theta_k=\lambda\theta_v.
	$
	By Remark \ref{rem:parameter-conversion},
	$
	\alpha_0=\alpha,
	\alpha_1=\beta+\theta_k-1.
	$
	Applying Proposition~\ref{thm:recurrence} with $t=1$ gives
	\[
	\beta+\theta_k-1
	=q\theta_{k-1}\lambda
	-\frac{\theta_v-\theta_k}{\theta_k}\alpha.
	\]
	Since $q\theta_{k-1}=\theta_k-1$, we obtain
	\begin{equation}\label{eq:onehalf-double-count}
		(\theta_v-\theta_k)\alpha+\theta_k\beta
		=\theta_k(\lambda-1)(\theta_k-1).
	\end{equation}
	Using the definition of $n$, we therefore have
	\[
		\alpha\theta_v
		=\theta_k\bigl((\lambda-1)(\theta_k-1)-\beta+\alpha\bigr)
		=\theta_k(\theta_k\lambda-n).
	\]
	In particular, if $\alpha>0$, then $\theta_v=\frac{\theta_k(\theta_k\lambda-n)}{\alpha},
	b=\frac{\lambda(\theta_k\lambda-n)}{\alpha}.$

	\item[\rm(ii)] For the inequality, fix a point $x$.
	For each $2$-subspace $U$ containing $x$, let $r_U$
	be the number of blocks containing $U$.
	All sums below are over such subspaces $U$.
	Define
	\[
	s_0=\sum_U1,\qquad
	s_1=\sum_Ur_U,\qquad
	s_2=\sum_Ur_U^2.
	\]
	There are $\theta_{v-1}$ such subspaces, so
	$s_0=\theta_{v-1}$.
	Each of the $\lambda$ blocks through $x$ contains
	$\theta_{k-1}$ such subspaces.
	Hence $s_1=\lambda\theta_{k-1}.$

	Summing $f(x,B)=\beta$ over all blocks $B$ containing
	$x$ gives
	\[
	\lambda\beta
	=q\sum_Ur_U(r_U-1)
	=q(s_2-s_1).
	\]
	Indeed, for each $U$, there are $r_U(r_U-1)$ ordered
	pairs of distinct blocks $(A,B)$ containing $U$.
	Each pair contributes the $q$ points of $U$ other than $x$.
	Conversely, each counted flag determines the unique
	$2$-subspace spanned by $x$ and its other point.
	
	Using
	\[
	s_0=\frac{\theta_v-1}{q},
	\qquad
	s_1=\frac{\lambda(\theta_k-1)}{q},
	\qquad
	s_2=\frac{\lambda(\theta_k-1+\beta)}{q},
	\]
	together with \eqref{eq:onehalf-double-count}, we obtain
\begingroup
\allowdisplaybreaks[4]
\begin{align*}
		0
		&\le
		\sum_U\left(r_U-\frac{s_1}{s_0}\right)^2\\
		&=
		s_2-\frac{2s_1^2}{s_0}+\frac{s_1^2}{s_0}\\
		&\overset{\eqref{eq:onehalf-double-count}}{=}
		\frac{\lambda}{q}
		\left(
		\lambda(\theta_k-1)
		-\frac{\theta_v-\theta_k}{\theta_k}\alpha
		-\frac{\lambda(\theta_k-1)^2}{\theta_v-1}
		\right)\\
		&=
		\frac{\lambda(\theta_v-\theta_k)}{q}
		\left(
		\frac{\lambda(\theta_k-1)}{\theta_v-1}
		-\frac{\alpha}{\theta_k}
		\right)\\
		&=
		\frac{\lambda(\theta_v-\theta_k)}
		{q\theta_k(\theta_v-1)}
		\left(
		\lambda\theta_k(\theta_k-1)-(\theta_v-1)\alpha
		\right)\\
		&=
		\frac{\lambda(\theta_v-\theta_k)}
		{q\theta_k(\theta_v-1)}
		\left(
		\lambda\theta_k(\theta_k-1)
		-\theta_k(\theta_k\lambda-n)+\alpha
		\right)\\
		&=
		\frac{\lambda(\theta_v-\theta_k)
			\left( \alpha-\theta_k(\lambda-n)\right) }
		{q\theta_k(\theta_v-1)}.
\end{align*}
\endgroup
	Since $\lambda>0$ and $k<v$, the coefficient of
	$\alpha-\theta_k(\lambda-n)$ is positive.
	Thus $\alpha\ge\theta_k(\lambda-n).$
	
	Finally, suppose that $\alpha=\theta_k(\lambda-n)$.
	The preceding identity gives
	$\sum_U
	\left(r_U-\frac{s_1}{s_0}\right)^2=0.$
	Each summand is nonnegative, so
	$r_U=\frac{s_1}{s_0}
	=\lambda\frac{\theta_{k-1}}{\theta_{v-1}}$
	for every $2$-subspace $U$ containing $x$.
	Since $x$ was arbitrary, every $2$-subspace of $V$
	lies in exactly
	$\lambda\theta_{k-1}/\theta_{v-1}$ blocks.
	Thus $\cD$ is a
	$2$-$(v,k,\lambda\theta_{k-1}/\theta_{v-1})_q$ design.
	
	Conversely, suppose that $\cD$ is a subspace $2$-design.
	Then $r_U$ is constant over all $2$-subspaces $U$.
	For each fixed point $x$, this constant equals
	$s_1/s_0$ and hence
$\sum_U
	\left(r_U-\frac{s_1}{s_0}\right)^2=0.$
	The preceding identity, together with $\lambda>0$
	and $k<v$, now gives
	$\alpha=\theta_k(\lambda-n)$.
	\end{enumerate}
\end{proof}
	
	\begin{theorem}\label{thm:onehalf-duality}
		Let $2\le k\le v-2$ and let $\cD=(V,\cB)$ be a
		$1\frac12$-$(v,k,\lambda;\alpha,\beta)_q$ design
		with $\lambda>0$.
		Fix a nondegenerate symmetric bilinear form on $V$.
		Then the dual design
		$\cD^\perp=(V,\cB^\perp),$ where $
		\cB^\perp=\{B^\perp:B\in\cB\},$
		is a
		$1\frac12$-$(v,v-k,\lambda^\perp;
		\alpha^\perp,\beta^\perp)_q$ design with
		\[
			\lambda^\perp
			=\lambda\frac{\theta_{v-k}}{\theta_k},
			\alpha^\perp
			=\frac{\theta_{v-k}}{\theta_v}
			\left(\theta_{v-k}\lambda^\perp-q^{v-2k}n\right),
			\beta^\perp
			=\alpha^\perp+q^{v-2k}n
			-\lambda^\perp-\theta_{v-k}+1,
		\]
		where $n=\lambda+\theta_k+\beta-\alpha-1$.
	\end{theorem}
	\begin{proof}
	
		Apply \cref{thm:half-design-duality} with $t=1$.
		Substituting $\alpha_0=\alpha$ and $\alpha_1=\beta+\theta_k-1$ into its formulas and using
		\[
		n=\lambda+\alpha_1-\alpha_0,
		\qquad
		\alpha\theta_v=\theta_k(\theta_k\lambda-n)
		\]
		from Lemma \ref{lem:onehalf-parameters}, we obtain
		\[
			\lambda^\perp
			=\lambda\frac{\theta_{v-k}}{\theta_k},\quad
			\alpha_0^\perp
			=\frac{\theta_{v-k}}{\theta_v}
			\left(\theta_{v-k}\lambda^\perp-q^{v-2k}n\right),\quad
			\alpha_1^\perp
			=\alpha_0^\perp+q^{v-2k}n-\lambda^\perp.
		\]
		Excluding the distinguished dual block gives
		\[
			\alpha^\perp
			=\alpha_0^\perp,\quad
			\beta^\perp
			=\alpha_1^\perp-\theta_{v-k}+1
			=\alpha^\perp+q^{v-2k}n
			-\lambda^\perp-\theta_{v-k}+1.
		\]
		
	\end{proof}
	
	\begin{remark}
		The supplementary design of a $q$-analog of a
		$t\frac12$-design is not necessarily a $q$-analog of a
		$t\frac12$-design.
		For example, let $\mathcal S$ be a $2$-spread of a
		$4$-dimensional space $V$ and put
		$\cD=\left[ V\atop 2\right] \setminus\mathcal S$.
		Then $(V,\mathcal S)$ is a $q$-analog of a $1\frac12$-design.
		Fix a point $a$ and let $S_a$ be the unique spread element
		containing $a$.
		For $B\in\cD$ with $a\notin B$, the flag count in
		$(V,\cD)$ is $f(a,B)
		=\theta_2-\theta_{\dim(B\cap S_a)}.$
	
		Indeed, each point $x\in B$ determines the unique
		$2$-subspace $\langle a,x\rangle$.
		This subspace belongs to $\mathcal S$ exactly when $x\in S_a$.
		The intersection dimension can be $0$ or $1$,
		giving flag counts $q+1$ and $q$, respectively.
		Thus $(V,\cD)$ is not a $q$-analog of a $1\frac12$-design.
	\end{remark}

	\begin{theorem}\label{thm:spread}
		A $1\frac12$-$(v,k,\lambda;\alpha,\beta)_q$ design satisfies
		$\alpha=\beta=0$ if and only if its blocks form a $k$-spread of $V$.
		In particular, $\lambda=1$.
	\end{theorem}
	
	\begin{proof}
		A $k$-spread has $\lambda=1$ and no flags counted by $\alpha$ or
		$\beta$. Conversely, suppose that $\alpha=\beta=0$ and that two
		distinct block occurrences $A$ and $B$ contain a common point $a$.
		Since $k\ge2$, choose $x\in A\setminus\{a\}$.
		If $x\in B$, the pair $(x,A)$ contributes to $f(a,B)=\beta$;
		otherwise, $(a,A)$ contributes to $f(x,B)=\alpha$.
		Both are impossible. Thus distinct blocks have no common point.
		Since every point lies in $\lambda>0$ blocks, the blocks form a
		$k$-spread and $\lambda=1$.
	\end{proof}
	
\begin{remark}\label{rem:q-srg}
	Theorem~\ref{thm:spread} also gives a connection with
	$q$-analogs of strongly regular graphs.
	Let $\Gamma$ be a $k$-regular strongly regular $q$-ary
	graph on $V$, where $1\le k\le v-2$.
	For each point $X$, let $N_\Gamma(X)$ denote the
	$(k+1)$-subspace corresponding to its closed neighborhood.
	Let
	\[
	\cB_\Gamma=
	\left\{
	N_\Gamma(X):X\in\left[ V\atop 1\right] 
	\right\},
	\]
	where repeated neighborhoods are included only once.
	
	By the classification in \cite{BraunEtAl2024}, there are two cases.
	In the first case, $\cB_\Gamma$ is a $(k+1)$-spread,
	so Theorem~\ref{thm:spread} applies.
	In the second case, the neighborhoods are the hyperplanes
	arising from a symplectic polarity. They form a
	subspace $2$-$(v,v-1,\theta_{v-2})_q$ design.
	Since every subspace $2$-design is a $q$-analog of a
	$1\frac12$-design, $(V,\cB_\Gamma)$ is a $q$-analog of a
	$1\frac12$-design in both cases.
\end{remark}

\subsection{$q$-Analogs of $1\frac{1}{2}$-designs in polar spaces}

We construct subspace $1\frac12$-designs from designs
in symplectic polar spaces.
Finite classical polar spaces arise from nondegenerate
alternating or Hermitian forms, or nonsingular quadratic forms.
The Hermitian case requires $q$ to be a square.
The quadratic case gives the hyperbolic, parabolic,
and elliptic types.
For further details on these spaces and their designs,
see \cite{KSW2025}.

We focus on the symplectic type.
Let $V$ be a $2m$-dimensional vector space over $\GF(q)$,
equipped with a nondegenerate alternating bilinear form
$\langle\cdot,\cdot\rangle$.
This form is called a \emph{symplectic form}.
For a subspace $U\le V$, define
\[
U^\perp=
\left\{
z\in V:
\langle z,u\rangle=0
\text{ for all }u\in U
\right\}.
\]
Throughout this subsection, duality refers to symplectic
duality with respect to this form.

A subspace $U\le V$ is \emph{totally isotropic} if
$\langle u,w\rangle=0$ for all $u,w\in U$,
or equivalently, if $U\le U^\perp$.
The associated \emph{symplectic polar space} $\mathcal P$
consists of all totally isotropic subspaces of $V$,
with incidence given by inclusion.
It is denoted by $\mathrm{Sp}(2m,q)$,
and it has the type $\mathrm{Sp}(q)$.

Since the form is alternating, every point of $V$ is isotropic.
The maximal totally isotropic subspaces have dimension $m$.
They are called \emph{generators} or \emph{Lagrangian subspaces}.
Thus $\mathcal P$ has rank $m$.
Every Lagrangian subspace $B$ satisfies $B^\perp=B$.

The polar type parameter $\epsilon$ is defined by requiring
each totally isotropic $(m-1)$-subspace to lie in exactly
$q^{1+\epsilon}+1$ generators.
For such a subspace $U$, the quotient $U^\perp/U$
is a two-dimensional symplectic space.
The generators containing $U$ correspond to the points
of this quotient, so there are exactly $q+1$ of them.
Hence $\epsilon=0$ for the symplectic type.


\begin{definition}\label{def:symplectic-polar-design}
	Let $V$ be a $2m$-dimensional vector space over $\GF(q)$,
	equipped with a nondegenerate alternating bilinear form.
	For integers $1\le t\le k\le m$ and $\lambda\ge0$,
	a \emph{symplectic polar $t$-design} with parameters
	$t$-$(m,k,\lambda)$ is a pair $\cD=(V,\cB)$,
	where $\cB$ is a set of totally isotropic $k$-subspaces
	of $V$, called \emph{blocks}, such that every totally
	isotropic $t$-subspace of $V$ is contained in exactly
	$\lambda$ blocks.
\end{definition}

The following reduction formula gives the replication
numbers and the number of blocks.
\begin{lemma}[{\cite[Lemma~5]{KSW2025}}]
	\label{lem:polar-reduction}
	Let $(V,\cB)$ be a symplectic polar
	$t$-$(m,k,\lambda)$ design.
	For every $0\le s\le t$, it is also a symplectic polar
	$s$-$(m,k,\lambda_s)$ design, where
	\[
	\lambda_s
	=
	\lambda
	\frac{\genfrac{[}{]}{0pt}{}{m-s}{t-s}}
	{\genfrac{[}{]}{0pt}{}{k-s}{t-s}}
	\prod_{j=m-t+1}^{m-s}(q^j+1).
	\]
	In particular, $\lambda_0=|\cB|$ and $\lambda_1$
	is the number of blocks through each point.
\end{lemma}

The next theorem shows that a symplectic polar $2$-design
whose blocks are Lagrangian subspaces yields a $q$-analog of a
$1\frac12$-design in $V$.
\begin{theorem}\label{thm:polar-subsystem}
	Let $V=\GF(q)^{2m}$ be equipped with a
	nondegenerate alternating bilinear form, where $m\geq2$.
	Let $\mathcal B$ be the block set of a symplectic polar
	$2$-$(m,k,\nu)$ design with $2\leq k\leq m$
	and $\nu>0$.
	Then $(V,\mathcal B)$ is a q-analog of a
	$1\frac12$-design if and only if $k=m$.
	In this case, $(V,\mathcal B)$ is a
	$1\frac12$-$(2m,m,\lambda;\alpha,\beta)_q$ design,
	where
	\[
	\lambda=\nu(q^{m-1}+1),\qquad
	\alpha=\nu\theta_{m-1},\qquad
	\beta=(\nu-1)(\theta_m-1).
	\]
	Moreover, $|\mathcal B|=\nu(q^{m-1}+1)(q^m+1),$
	and $(V,\mathcal B)$ is not a subspace $2$-design.
\end{theorem}

\begin{proof}
	By Lemma~\ref{lem:polar-reduction}, every point of $V$ is contained in
	exactly
	$\lambda
	=\nu\frac{\theta_{m-1}}{\theta_{k-1}}
	(q^{m-1}+1)$
	blocks. Hence $(V,\mathcal B)$ is a subspace
	$1$-design.
	
	Fix a point $p$ and a block $B\in\mathcal B$.
	If $p\in B$, then every point $x\in B$ with
	$x\ne p$ spans a totally isotropic $2$-subspace
	with $p$. It is easy to compute that
	$f(p,B)=(\nu-1)(\theta_k-1).$

	Suppose that $p\notin B$. For a point $x\in B$,
	the $2$-subspace $\langle p,x\rangle$ is totally
	isotropic if and only if $x\in p^\perp$.
	Consequently, $f(p,B)=\nu\theta_{\dim(B\cap p^\perp)}.$
	Since $p^\perp$ is a hyperplane and
	$B\leq p^\perp$ if and only if $p\in B^\perp$,
	we have
	\[
	f(p,B)=
	\begin{cases}
		\nu\theta_k,
		& p\in B^\perp,\ p\notin B,\\
		\nu\theta_{k-1},
		& p\notin B^\perp.
	\end{cases}
	\]
	
	If $k<m$, then $B< B^\perp< V.$
	Thus there exist points $p_1$ and $p_2$ such that
	$p_1\in B^\perp$, $p_1\notin B$ and
	$p_2\notin B^\perp$. Since
	\[
	f(p_1,B)-f(p_2,B)
	=\nu(\theta_k-\theta_{k-1})
	=\nu q^{k-1}>0,
	\]
	the flag count is not constant for points outside
	$B$. Hence $(V,\mathcal B)$ is not a $q$-analog of
	a $1\frac12$-design.
	
	Conversely, if $k=m$, then $B=B^\perp$ for every
	$B\in\mathcal B$. It follows that
	\[
	f(p,B)=
	\begin{cases}
		\nu\theta_{m-1}, & p\notin B,\\
		(\nu-1)(\theta_m-1), & p\in B.
	\end{cases}
	\]
	Thus $(V,\mathcal B)$ is a $q$-analog of a
	$1\frac12$-design with the asserted parameters.
	The replication number and the number of blocks
	follow from Lemma~\ref{lem:polar-reduction}.
	
	Finally, every totally isotropic $2$-subspace is
	contained in exactly $\nu$ blocks, whereas every
	non-totally-isotropic $2$-subspace is contained
	in no block. Since both types of $2$-subspaces
	exist and $\nu>0$, the resulting design is not
	a subspace $2$-design.
\end{proof}

Taking all Lagrangian subspaces gives the following
family.

\begin{corollary}\label{thm:symplectic}\cite{SongTranel2022}
Let $V=\GF(q)^{2m}$ 
and $\mathcal L_m$ be the set of all Lagrangian
subspaces of $V$.
	Then $(V,\mathcal L_m)$ is a 
	$1\frac12$-$(2m,m,\lambda;\alpha,\beta)_q$
	design, where
	\[
		\lambda=\prod_{j=1}^{m-1}(q^j+1),\quad
		\alpha=\theta_{m-1}\prod_{j=1}^{m-2}(q^j+1),\quad
		\beta=(\theta_m-1)
		\left(\prod_{j=1}^{m-2}(q^j+1)-1\right).
	\]
\end{corollary}

\begin{proof}
	
It is obvious that  $(V,\mathcal L_m)$ is the symplectic
	polar complete $2$-$(m,m,\nu)$ design with $\nu=\prod_{j=1}^{m-2}(q^j+1)$.
	Applying Theorem~\ref{thm:polar-subsystem} gives the asserted parameters.
\end{proof}

	\begin{remark}
		By \cite[Section~7.1, Table~3]{KSW2025},
		symplectic polar $2$-$(m,m,\nu)$ designs exist for
		\[
		(q,m,\nu)\in
		\{(2,4,5),(2,4,6),(2,4,7),(3,4,20)\}.
		\]
		For $q=2$, these follow from the listed parabolic
		designs, since parabolic and symplectic polar spaces
		of the same rank are isomorphic in even characteristic.
		The case $(q,m,\nu)=(3,4,20)$ is listed directly
		for the symplectic type.
		
		Applying Theorem~\ref{thm:polar-subsystem} gives
		$q$-analogs of $1\frac12$-designs with the following parameters:
		\[
		\begin{array}{ccc|rrrr}
			q&m&\nu&\lambda&\alpha&\beta&|\mathcal B|\\ \hline
			2&4&5 &45 &35 &56 &765\\
			2&4&6 &54 &42 &70 &918\\
			2&4&7 &63 &49 &84 &1071\\
			3&4&20&560&260&741&45920
		\end{array}
		\]
	\end{remark}

	\subsection{Field reduction}
	The base field of a vector space will be reduced or lifted in this subsection. Let $V$ be an $m$-dimensional vector space over $\GF(q^l)$. Then $V$ can be viewed as an $ml$-dimensional vector space over $\GF(q)$. Similarly, a $k$-dimensional subspace of $V$ over $\GF(q^l)$ is identified with a $kl$-dimensional subspace of $V$ over $\GF(q)$.
	
	Conversely, let $V$ be an $ml$-dimensional vector space over $\GF(q)$. Take a $\GF(q)$-subspace $B$ of $V$, denote by $\widehat B$ the span of $B$ over $\GF(q^l)$, i.e., $\widehat B=\left\langle B \right\rangle_{\GF(q^l)} $. In particular, $V=\widehat V$, but a point $p$ of $V$ is a  one-dimensional subspace over $\GF(q)$ and its lift $\widehat p\in \widehat V$ is characterized by $\widehat p=\left\langle p \right\rangle_{\GF(q^l)} $.

	\begin{theorem}\label{thm:field-reduction}
	Let $m,l\ge 2$ and $V$ be an $m$-dimensional vector space over $\GF(q^l)$. Suppose that $\cB$ is a collection of $lk$-subspaces of $V$ over $\GF(q)$ and 
	 $(V,\widehat\cB)$ is a
		$1\frac12$-$(m,k,\lambda;\alpha,\beta)_{q^l}$ design, where $\widehat{\cB}
		=\{\widehat B:B\in\cB\}$.
		 Then $(V,\cB)$ is a
		$1\frac12\text{-}
		\left(
		ml,l k,\lambda;\
		\theta_l\alpha,\,
		(\theta_l-1)(\lambda-1)+\theta_l\beta
		\right)_q$
		design.
	\end{theorem}
	
	\begin{proof}
		
		Fix a $\GF(q)$-point $ p$.
		Since each block is a $\GF(q^l)$-subspace, it contains $p$
		if and only if it contains $\widehat p$. Hence exactly
		$\lambda$ blocks contain $p$.
		
		Fix a block $B$. We count flags $(x,A)$ such that $x$ is a
		$\GF(q)$-point of $B$, $x\ne p$, $A\ne B$ and $\left\langle p,x\right\rangle \le_{\GF(q)} A$.
		If $\widehat x\ne\widehat p$, then $(\widehat x,A)$ is a flag
		of the original design for $(\widehat p,B)$. Conversely, each
		such flag $(y,A)$ gives exactly $\theta_l$ pairs $(x,A)$,
		one for each $\GF(q)$-point $x$ of $y$.
		
		Suppose first that $p\notin B$. Then $\widehat p\cap B=\{0\}$,
		so every point $x$ of $B$ satisfies $\widehat x\ne\widehat p$.
		The original design has $\alpha$ flags for $(\widehat p,B)$.
		Hence the number of pairs is $\theta_l\alpha$.
		
		Now suppose that $p\in B$ (as a $\GF(q)$-subspace). Then $\widehat p\in B$  (as a $\GF(q^l)$-subspace).
		The points $x$ with $\widehat x\ne\widehat p$ contribute
		$\theta_l\beta$ pairs. The remaining choices for $x$ are the
		$\theta_l-1$ $\GF(q)$-points in $\widehat p$ other than $p$.
		For each such $x$, every block through $p$ also contains $x$.
		Excluding $B$ leaves $\lambda-1$ choices for $A$.
		Thus the number of pairs is
		$(\theta_l-1)(\lambda-1)+\theta_l\beta.$
	
	\end{proof}
	
	\begin{corollary}\label{cor:classification-omega-ld-d}
		Let $m\ge3$, $l\ge1$ and $1\le d\le m-1$.
		Regard $V=\GF(q^l)^m$ as an $ml$-dimensional vector space
		over $\GF(q)$. Let
		\[
		\mathcal B_d=\Omega_{ld}^{\,d}
		=\left\{
		B\le V:
		\dim_{\GF(q)}B=ld,\ 
		\dim_{\GF(q^l)}\langle B\rangle_{\GF(q^l)}=d
		\right\}.
		\]

		\begin{enumerate}[label=\textup{(\roman*)}]
			\item If $d=1$ and $l\ge2$, then $\mathcal B_1$ is the Desarguesian $l$-spread.
		Therefore, it gives a $1\frac12$-$(ml,l,1;0,0)_q$ design.
			
			\item If $d\ge2$, 
			then $(V,\mathcal B_d)$ is a
			$1\frac12$-$(ml,dl,\lambda;\alpha,\beta)_q$ design, where
			\[\lambda=\qbinom[q^l]{m-1}{d-1},
			\quad
			\mu=\qbinom[q^l]{m-2}{d-2},\quad
			\alpha=\theta_{ld}\mu,
			\quad
			\beta=(\theta_l-1)(\lambda-1)
			+(\theta_{ld}-\theta_l)(\mu-1).
			\]
			For $l=1$, this is the complete $2$-$(m,d,\mu)_q$ design.
			For $l\ge2$, it is neither a spread nor a subspace $2$-design.
		\end{enumerate}
	\end{corollary}
	
\begin{proof}
	For each $B\in\mathcal B_d$, we have
	$B\le\langle B\rangle_{\GF(q^l)}$.
	Both spaces have dimension $dl$ over $\GF(q)$, so they are equal.
	Conversely, every $d$-dimensional $\GF(q^l)$-subspace of $V$
	belongs to $\mathcal B_d$.
	Thus $\mathcal B_d$ consists of all $d$-dimensional
	$\GF(q^l)$-subspaces of $V$.
	These form a single $\GL(m,q^l)$-orbit
	of size $\qbinom[q^l]{m}{d}$.
	
	If $d=1$ and $l\ge2$, every $\GF(q)$-point lies in a unique
	one-dimensional $\GF(q^l)$-subspace. Hence $\mathcal B_1$
	is the Desarguesian $l$-spread.
	Applying Theorem \ref{thm:spread}, we get \textup{(i)}.
	
	Suppose that $d\ge2$.
	Over $\GF(q^l)$, the blocks form the complete
	$2$-$(m,d,\mu)_{q^l}$ design and every point lies in
	$\lambda$ blocks, where $\mu=\left[ m-2\atop d-2\right]_{q^l} ,$ and $\lambda=\left[ m-1\atop d-1\right]_{q^l}$.
	If $l=1$, direct counting gives
	\[
	\alpha=\theta_d\mu,\qquad
	\beta=(\theta_d-1)(\mu-1),
	\]
	which agree with the formulas below since $\theta_1=1$.
	For $l\ge2$, the complete $2$-design is a
	$1\frac12\text{-}\mathopen{}\left(
	m,d,\lambda;
	\qbinom[q^l]{d}{1}\mu,\,
	\left(\qbinom[q^l]{d}{1}-1\right)(\mu-1)
	\right)_{q^l}$
	design. Theorem~\ref{thm:field-reduction} gives
	\[
	\alpha
	=\theta_{ld}\mu,\quad
	\beta
	=(\theta_l-1)(\lambda-1)
	+(\theta_{ld}-\theta_l)(\mu-1).
	\]
	
	Finally, suppose that $l\ge2$.
	A one-dimensional $\GF(q^l)$-subspace contains a
	$2$-dimensional $\GF(q)$-subspace. Its $\GF(q^l)$-span
	is that one-dimensional subspace, so it lies in exactly
	$\lambda$ blocks.
	The $\GF(q)$-span of two $\GF(q^l)$-independent vectors
	is also two-dimensional, but its $\GF(q^l)$-span has
	dimension $2$. It therefore lies in exactly $\mu$ blocks.
	Since $2\le d<m$, we have
	\[
	\frac{\lambda}{\mu}
	=
	\frac{q^{l(m-1)}-1}{q^{l(d-1)}-1}>1.
	\]
	Thus $(V,\mathcal B_d)$ is not a subspace $2$-design.
	Moreover, $\lambda>\mu\ge1$, so it is not a spread.
\end{proof}

\begin{corollary}\label{cor:field-reduced-symplectic}
Let $m,l\ge2$ and $\nu\ge1$ be integers.
Let $V=\GF(q^l)^{2m}$ carry a nondegenerate alternating
$\GF(q^l)$-bilinear form.
Suppose that $\cB_{\nu}$ is a collection of $ml$-subspaces of $V$ over $\GF(q)$ and $(V,\widehat\cB_\nu)$ is a symplectic polar
$2$-$(m,m,\nu)$ design, where $\widehat{\cB_{\nu}}
=\{\widehat B:B\in\cB_{\nu}\}$.
	 Then $(V, \cB_\nu)$ is a 
	$1\frac12$-$(2ml,ml,\lambda;\alpha,\beta)_q$ design, where
	\[
		\lambda = \nu(q^{l(m-1)}+1),\quad
		\alpha  = \nu\theta_{l(m-1)},\quad
		\beta   = (\theta_l-1)(\lambda-1)
		+(\theta_{ml}-\theta_l)(\nu-1).
	\]
	It has $\lambda(q^{ml}+1)$ blocks and is not a subspace
	$2$-design.
\end{corollary}

\begin{proof}
	By Theorem~\ref{thm:polar-subsystem}, applied over $\GF(q^l)$,
	the incidence structure $(V,\widehat\cB_\nu)$ is a
	\[
	1\frac12\text{-}\mathopen{}\left(
	2m,m,\lambda;\
	\nu\qbinom[q^l]{m-1}{1},\,
	(\nu-1)\left(\qbinom[q^l]{m}{1}-1\right)
	\right)_{q^l}
	\]
	design, where $\lambda=\nu(q^{l(m-1)}+1)$.
	
	Applying Theorem~\ref{thm:field-reduction}, we obtain a
	$1\frac12$-$(2ml,ml,\lambda;\alpha,\beta)_q$ design with
	\[
	\begin{aligned}
		\alpha
		&=\theta_l\nu\qbinom[q^l]{m-1}{1}
		=\nu\theta_{l(m-1)},\\
		\beta
		&=(\theta_l-1)(\lambda-1)
		+\theta_l(\nu-1)\left(\qbinom[q^l]{m}{1}-1\right)\\
		&=(\theta_l-1)(\lambda-1)
		+(\theta_{ml}-\theta_l)(\nu-1).
	\end{aligned}
	\]
	Here we used
	$\theta_l\qbinom[q^l]{j}{1}=\theta_{lj}$.
	Distinct blocks remain distinct after restriction of scalars,
	so the resulting design is simple.
	Counting point--block incidences gives
	\[
	|\cB_{\nu}|
	=\frac{\lambda\theta_{2ml}}{\theta_{ml}}
	=\lambda(q^{ml}+1).
	\]
	
	Finally, fix a block $B$.
	Since $l\ge2$, a one-dimensional $\GF(q^l)$-subspace of $B$
	contains a $2$-dimensional $\GF(q)$-subspace.
	Its $\GF(q^l)$-span is that one-dimensional subspace,
	so it lies in exactly $\lambda$ blocks.
	
	Since $m\ge2$, we can also choose two $\GF(q^l)$-independent
	vectors in $B$. Their $\GF(q)$-span has dimension $2$,
	and their $\GF(q^l)$-span is a totally isotropic
	$2$-subspace. A block contains the former
	if and only if it contains the latter.
	Thus this $\GF(q)$-subspace lies in exactly $\nu$ blocks.
	Since $\lambda>\nu$, the resulting design is not a
	subspace $2$-design.
\end{proof}

\section{Conclusion}\label{5}

We introduced $q$-analogs of $t\frac12$-designs and determined
when they can have strength strictly between $t$ and $t+1$.
For $2\le t<k\le v$, we proved that the $q$-analogs of $t\frac12$-designs
are precisely the subspace $(t+1)$-designs.
Our proof reduced the problem to $t=2$ by taking derived designs. It follows that only the case $t=1$ provides genuine $q$-analogs of $t\frac12$-designs.

We constructed $q$-analogs of $1\frac12$-designs from designs in symplectic polar spaces
and by field reduction. We also characterized a spread by connecting to a $q$-analog of a $1\frac12$-design with two flag counts vanishing.

A natural next question is how to construct more $q$-analogs of $1\frac12$-designs that are not subspace
$2$-designs.

\appendix

\section{Appendix}
\label{app:duality}

\begin{proof}[Proof of Lemma \ref{pair}]
	For $i=1,2$, put $C_i=H_i\cap B_i$.
	Choose subspaces $A_i$ and $D_i$ such that
	\[
	H_i=C_i\oplus A_i,
	\qquad
	B_i=C_i\oplus D_i.
	\]
	Then
	\[
	H_i+B_i=C_i\oplus A_i\oplus D_i.
	\]
	Choose a complement $R_i$ of $H_i+B_i$ in $V$. Thus,
	\[
	V=C_i\oplus A_i\oplus D_i\oplus R_i.
	\]
	
	The corresponding summands in these two decompositions
	have the same dimensions.
	Choosing an ordered basis for each summand of the two direct sum decompositions respectively, there exists an invertible linear map $g$ induced by the transition matrix between these two ordered bases such that
	\[
	g(C_1)= C_2,\qquad
	g(A_1)= A_2,\qquad
	g(D_1)= D_2,\qquad
	g(R_1)= R_2.
	\]
	Hence the invertible linear map
	$g:V\to V$ satisfies
	\[
	g(H_1)=H_2,
	\qquad
	g(B_1)=B_2.
	\]
	
	For every subspace $Z\le V$, since invertible linear maps preserve direct sums, we have
	\[
	Z\oplus H_1=V
	\quad\Longleftrightarrow\quad
	g(Z)\oplus H_2=V.
	\]
	Hence $Z\mapsto g(Z)$ is a bijection from
	$\mathcal C_1$ to $\mathcal C_2$, with inverse
	$Y\mapsto g^{-1}(Y)$.
	
	Since $g$ is invertible and $g(B_1)=B_2$, we also have
	\[
	g(Z\cap B_1)=g(Z)\cap g(B_1)=g(Z)\cap B_2.
	\]
	Therefore,
	\[
	\begin{aligned}
		g(\mathcal F_1)
		&=\{g(Z\cap B_1):Z\in\mathcal C_1\}\\
		&=\{g(Z)\cap B_2:Z\in\mathcal C_1\}\\
		&=\{Y\cap B_2:Y\in\mathcal C_2\}\\
		&=\mathcal F_2.
	\end{aligned}
	\]
\end{proof}	

\begin{proof}[Finial proof of Theorem \ref{thm:half-design-duality}]
We calculate the values $\alpha_i^{\perp}$. By \eqref{eq:epsilon-definition},
define its deviation parameters by
\[
\eps_i^\perp
=
\theta_{v-t}\alpha_i^\perp
-\lambda^\perp\theta_{v-k-t}
(\theta_{v-k}-\theta_i), \quad \alpha^{\perp}_i=\alpha^{\perp}(T,B^{\perp})\ \text{with} \ \dim(T\cap B^{\perp})=i.
\]

Then setting $\dim (T\cap B^\perp)=t$ in \eqref{eq:duality-complement-sum} yields
\begin{equation}\label{eq:duality-endpoint}
	\eps_t^\perp
	=
	(-1)^tq^{\,v-(t+2)k+\binom t2+t}
	q^{t(v-t)}\eps_0
	=
	(-1)^t
	q^{\,(t+1)v-(t+2)k-\binom t2}\eps_0,
\end{equation}
where we use 	
$|\{X:X\oplus T^\perp=V\}|
=
q^{t(v-t)}.$
Applying \eqref{eq:epsilon-recurrence} to $\cD^\perp$ gives
\[
\eps_{j+1}^\perp
=
-q^{v-k-j}
\frac{\theta_{k-t+j+1}}{\theta_{v-k-j}}
\eps_j^\perp.
\]
Hence
\[
\eps_j^\perp
=
-q^{-(v-k-j)}
\frac{\theta_{v-k-j}}{\theta_{k-t+j+1}}
\eps_{j+1}^\perp.
\]
For $\cD$, the same recurrence with index $t-j-1$ gives
\[
\eps_{t-j}
=
-q^{k-t+j+1}
\frac{\theta_{v-k-j}}{\theta_{k-t+j+1}}
\eps_{t-j-1}.
\]
Iterating these relations and substituting the endpoint value
yields
\[
\begin{aligned}
	\eps_i^\perp
	&=
	\left(
	\prod_{j=i}^{t-1}
	\left(
	-q^{-(v-k-j)}
	\frac{\theta_{v-k-j}}{\theta_{k-t+j+1}}
	\right)
	\right)\eps_t^\perp\\
	&\overset{\eqref{eq:duality-endpoint}}{=}
	(-1)^t
	q^{(t+1)v-(t+2)k-\binom t2}
	\left(
	\prod_{j=i}^{t-1}
	\left(
	-q^{-(v-k-j)}
	\frac{\theta_{v-k-j}}{\theta_{k-t+j+1}}
	\right)
	\right)\eps_0\\
	&=
	(-1)^t
	q^{(t+1)v-(t+2)k-\binom t2-(t-i)(v-t+1)}
	\left( 
	\prod_{j=i}^{t-1}
	\left(
	-q^{k-t+j+1}
	\frac{\theta_{v-k-j}}{\theta_{k-t+j+1}}
	\right)
	\right) \eps_0\\
	&=
	(-1)^t
	q^{(t+1)v-(t+2)k-\binom t2-(t-i)(v-t+1)}
	\eps_{t-i}\\
	&\overset{\eqref{eq:epsilon-definition}}{=}
	(-1)^t
	q^{v-(t+2)k+\binom t2+i(v-t+1)}
	\left(
	\theta_{v-t}\alpha_{t-i}
	-(\theta_k-\theta_{t-i})\theta_{k-t}\lambda
	\right).
\end{aligned}
\]
Hence
\[
\begin{aligned}
	\alpha_i^\perp
	&=
	\lambda^\perp
	\frac{\theta_{v-k-t}}{\theta_{v-t}}
	(\theta_{v-k}-\theta_i)
	+
	\frac{\eps_i^\perp}{\theta_{v-t}}\\
	&=
	\lambda^\perp
	\frac{\theta_{v-k-t}}{\theta_{v-t}}
	(\theta_{v-k}-\theta_i)
	+
	(-1)^t
	q^{\,v-(t+2)k+\binom t2+i(v-t+1)}
	\left(
	\alpha_{t-i}
	-
	\lambda\frac{\theta_{k-t}}{\theta_{v-t}}
	(\theta_k-\theta_{t-i})
	\right).
\end{aligned}
\]
\end{proof}
	\section*{Declaration of generative AI use}
The authors used GPT-6 (OpenAI) for English language editing
and to assist in developing the proof of the duality theorem (Theorem \ref{thm:half-design-duality}).
The authors take full responsibility for the mathematical
content and the final text of this paper.

\end{document}